\documentclass[a4paper,11pt,reqno]{amsart}

\usepackage[T1]{fontenc}
\usepackage{lmodern,microtype}
\usepackage[a4paper,textwidth=160mm,textheight=235mm,centering,headheight=14pt,headsep=7mm]{geometry}
\usepackage{amsmath,amssymb,mathtools,mathrsfs}
\usepackage{xcolor}
\usepackage[normalem]{ulem}
\usepackage[
  unicode,
  colorlinks=true,
  linkcolor=blue,
  citecolor=blue,
  urlcolor=black
]{hyperref}
\usepackage[noabbrev]{cleveref}
\numberwithin{equation}{section}
\allowdisplaybreaks[1]
\AtBeginDocument{%
  \setlength{\abovedisplayskip}{6pt plus 2pt minus 2pt}%
  \setlength{\belowdisplayskip}{6pt plus 2pt minus 2pt}%
  \setlength{\abovedisplayshortskip}{3pt plus 2pt}%
  \setlength{\belowdisplayshortskip}{4pt plus 2pt minus 1pt}%
}

\theoremstyle{plain}
\newtheorem{theorem}{Theorem}[section]
\newtheorem{lemma}[theorem]{Lemma}
\newtheorem{proposition}[theorem]{Proposition}
\newtheorem{corollary}[theorem]{Corollary}
\theoremstyle{remark}

\crefname{theorem}{Theorem}{Theorems}
\crefname{lemma}{Lemma}{Lemmas}
\crefname{proposition}{Proposition}{Propositions}
\crefname{corollary}{Corollary}{Corollaries}
\crefname{remark}{Remark}{Remarks}
\crefname{section}{Section}{Sections}
\newcommand{\R}{\mathbb{R}}
\newcommand{\cE}{\mathcal{E}}
\newcommand{\cH}{\mathcal{H}}
\newcommand{\eps}{\varepsilon}
\DeclareMathOperator{\diam}{diam}
\DeclareMathOperator{\dist}{dist}
\DeclareMathOperator{\supp}{supp}
\DeclareMathOperator{\diver}{div}

\hypersetup{
    pdftitle={Pohozaev identities for the fractional-logarithmic Laplacian},
    pdfauthor={Rui Chen},
    pdfsubject={Pohozaev identities and integration by parts for the fractional-logarithmic Laplacian}
}

\title[Fractional-logarithmic Pohozaev identities]
{Pohozaev identities for the fractional-logarithmic Laplacian}

\author{Huyuan Chen}
\address{Huyuan Chen:\ \, Center for Mathematics and Interdisciplinary Sciences, Fudan University,
Shanghai 200433, China\newline
\indent Shanghai Institute for Mathematics and Interdisciplinary Sciences, Shanghai 200433, China.}
\email{chenhuyuan@yeah.net, chenhuyuan@simis.cn}

\author{Rui Chen}
\address{Rui Chen:\ \, School of Mathematical Sciences, Fudan University, Shanghai 200433, China\newline
\indent Brandenburg University of Technology Cottbus--Senftenberg, Platz der Deutschen Einheit 1, 03046 Cottbus, Germany}
\email{chenrui23@m.fudan.edu.cn}

\subjclass[2020]{Primary 35R11; Secondary 35A15, 35A01, 35B65, 47G20.}

\keywords{fractional-logarithmic Laplacian, Pohozaev identity,
integration by parts, boundary regularity, Dirichlet problem,
nonexistence}

\begin{document}
\raggedbottom

\begin{abstract}
We establish Pohozaev and integration by parts identities
for the restricted fractional-logarithmic Laplacian, with
Fourier symbol $|\xi|^{2s}\ln|\xi|^2$, on bounded $C^{1,1}$
open sets for $0<s<1$. For bounded right-hand sides,
the generalized identity holds for $C^1$ vector fields
with bounded derivatives as a limit of regularized gradient
integrals. The boundary term involves the trace of
$u\sqrt{\ln(R/\delta)}/\delta^s$, where $\delta$ denotes
the distance to the boundary and $R$ is sufficiently large.
Compared with the fractional Pohozaev identity, the
dilation identity has boundary coefficient $\Gamma(1+s)^2$
and an additional fractional Dirichlet energy.
The proof combines the exterior asymptotic of
$(-\Delta)^{s+\ln}u$ with mollification of the zero extension.
We further establish $W^{1,1}(\R^n)$ regularity for bounded
data when $s\geq1/2$ and for locally Lipschitz autonomous
nonlinearities throughout $0<s<1$.
As applications, we derive boundary identities for Dirichlet
eigenfunctions and nonexistence results for supercritical
equations on sufficiently small star-shaped domains.
\end{abstract}

\maketitle
\section{Introduction and main results}
\label{sec:intro}

Let $n\geq1$, $0<s<1$ and let $\Omega\subset\R^n$ be a
nonempty bounded open set with $C^{1,1}$ boundary.
In this paper, we   shall establish Pohozaev and integration by parts identities for variational solutions of the 
Dirichlet problem
\begin{equation}\label{eq:problem}
 (-\Delta)^{s+\ln}u=f\quad\text{in }\Omega,\qquad
 u=0\quad\text{in }\Omega^c,
\end{equation}
where $f: \Omega\to \R$ and
$\Omega^c=\R^n\setminus\Omega$. We also study their applications
to semilinear equations and Dirichlet eigenfunctions.
Throughout the paper, $\Omega$   does not need to be connected.

The fractional-logarithmic Laplacian is defined for
$u\in\mathcal S(\R^n)$ by
\[
 (-\Delta)^{s+\ln}u
 =\left.\frac{d}{dt}(-\Delta)^tu\right|_{t=s},
 \qquad
 \widehat{(-\Delta)^{s+\ln}u}(\xi)
 =|\xi|^{2s}\ln|\xi|^2\,\widehat u(\xi),
\]
where $\widehat u$ denotes the unitary Fourier transform
and the multiplier is set equal to zero at $\xi=0$.

For $u\in C_c^2(\R^n)$, \cite[Theorem~1.1 $(ii)$]{CCH} provides the singular integral representation  
\[
 (-\Delta)^{s+\ln}u(x)
 ={\rm p.v.}\, \int_{\R^n}
 (u(x)-u(y))K_{s+\ln}(|x-y|)\,dy,
\]
where, for $r>0$,
\[
 K_{s+\ln}(r)=c_{n,s}(b_{n,s}-2\ln r)r^{-n-2s}
\]
with  $c_{n,s}=\frac{4^s s\Gamma(n/2+s)}{\pi^{n/2}\Gamma(1-s)}$ and $b_{n,s}=\partial_s\ln c_{n,s}$. 
Here $\Gamma$ denotes the gamma function, and the principal
value is taken by excluding $B_\eps(x)$ and letting
$\eps \to0^+$. Unlike the fractional Laplacian,
$(-\Delta)^{s+\ln}$ is not homogeneous under dilations,
and its integral kernel changes sign.

\subsection{Background on Pohozaev identities}

In 1965, Pohozaev~\cite{Pohozaev} established an integral
identity for semilinear Dirichlet problems 
 in which the boundary term is expressed in
terms of the normal derivative of the solution.
Pucci and Serrin~\cite{PucciSerrin} extended this identity
to general variational equations in 1986.
These identities have been used, in particular, to prove
nonexistence of solutions to critical and supercritical
equations on star-shaped domains.

For  {the} semilinear elliptic equation with the fractional Laplacian
\[(-\Delta)^s u=u^p\quad\text{in }\Omega, \qquad u=0\quad\text{in }\R^n\setminus\Omega,\]
Fall and Weth~\cite{FW2012}
obtained nonexistence results for positive solutions in the supercritical case ($p>\frac{n+2s}{n-2s}$) when $\Omega$ is bounded and star-shaped with respect to the origin, and in the subcritical case ($1<p<\frac{n+2s}{n-2s}$) when $\Omega$ is unbounded and star-shaped with respect to infinity. 
Ros-Oton and Serra announced the fractional Pohozaev identity
in~\cite{RS2012} and proved it in~\cite{RS2014P}.
More precisely, if $u\in H^s_0(\Omega)$ is a bounded solution of
$(-\Delta)^su=f(u)$ in a bounded $C^{1,1}$ domain $\Omega$, subject to the zero Dirichlet boundary condition  $u=0$ in $\Omega^c$  with  $f$ locally Lipschitz continuous, then
\begin{align}\label{poi-frac}
 \int_\Omega(x\cdot\nabla u)(-\Delta)^su\,dx
 &=\frac{2s-n}{2}\int_\Omega u(-\Delta)^su\,dx  -\frac{\Gamma(1+s)^2}{2}
 \int_{\partial\Omega}
 \Big( \frac{u}{\delta^s}\Big|_{\partial\Omega}\Big)^2
 (x\cdot\nu)\,d\sigma,
\end{align}
where $\delta(x)=\dist(x,\partial\Omega)$, $\nu$ is the
exterior unit normal to $\partial\Omega$ and $d\sigma$
is the surface measure (counting measure if $n=1$);
see~\cite[Theorem~1.1 and Proposition~1.6]{RS2014P}.
Thus the boundary trace of $u/\delta^s$ plays the role
of the normal derivative in the classical identity.
The proof relies on the boundary regularity estimates
in~\cite{RS2014B} and the asymptotic expansion of
$(-\Delta)^{s/2}u$ near $\partial\Omega$.
The corresponding integration by parts formula was
established in~\cite[Theorem~1.9]{RS2014P}.

 Subsequently, Ros-Oton and Serra  obtained nonexistence
results for a class of nonlocal equations with nonnegative
and possibly nonhomogeneous kernels in~\cite{RS2015N},
and extended the Pohozaev and integration by parts identities
to higher-order fractional Laplacians in~\cite{RS2015H}.
Ros-Oton, Serra and Valdinoci~\cite{RSV} established
analogous identities for anisotropic stable operators.
Using the $\mu$-transmission property and operator
factorization, Grubb~\cite{Grubb2015,Grubb2016} developed
boundary regularity and integration by parts formulas
for classical pseudodifferential operators on smooth domains,
including operators with variable coefficients.
For a survey on nonlocal Dirichlet problems and
Pohozaev identities, we refer to~\cite{RosOtonSurvey}; for more related topics on fractional-order operators, see \cite{BMS2017,DFW2021,DS2023,DFW2024} and the references therein.


Involving logarithmic type operators, Chen and Weth~\cite{CW}
initiated the Dirichlet theory of the logarithmic Laplacian
$(-\Delta)^{\ln}$, including its integral representation,
spectral properties, maximum principles and boundary
continuity. Hern\'andez-Santamar\'ia, L\'opez R\'ios and
Salda\~na~\cite{HLS} subsequently established the optimal
boundary decay estimate of order
$(\ln(1/\delta))^{-1/2}$ and a Hopf-type lemma.
Interior Schauder estimates and a Harnack inequality for
the logarithmic Laplacian were recently obtained by
Biswas, Roy, Sen and Sharma~\cite{BRSS}.

Very recently, Chen, Chen and Hauer~\cite{CCH} introduced
the fractional-logarithmic Laplacian
$(-\Delta)^{s+\ln}$ with $s\in(0,1)$, established its integral and extension
representations, developed the associated Dirichlet energy
spaces, and studied the Poisson problem and Dirichlet
eigenvalues. In~\cite{ChenPot}, the second author
developed the corresponding potential theory, global
regularity estimates and compact embeddings at the
critical Sobolev exponent.
The minimization of the first Dirichlet eigenvalue under
a volume constraint was studied by Chen, Chen and
Hua~\cite{CCHua}.
Biswas, Das and Sen~\cite{BDS} established Harnack
inequalities with tail terms and local H\"older estimates
for the fractional-logarithmic $p$-Laplacian, including
the linear case $p=2$.

The boundary regularity of solutions to~\eqref{eq:problem}
was established in~\cite{CCHBoundary}. In contrast to
the fractional Laplacian, the corresponding boundary
decay is of order $\delta^s/\sqrt{\ln(1/\delta)}$.
More precisely, for a fixed $R>e(1+\diam(\Omega))$,
the quotient
\[
 \frac{u(x)\sqrt{\ln(R/\delta(x))}}{\delta(x)^s}
\]
admits a continuous extension to $\partial\Omega$.
The boundary trace of this quotient, rather than that of
$u/\delta^s$, enters the Pohozaev and integration by parts
identities established in this paper.

\subsection{Main results}

We first introduce the energy spaces and quadratic forms
associated with~\eqref{eq:problem}. Throughout the paper,
we work with real-valued functions and write $\|\cdot\|_2$
for the $L^2(\R^n)$ norm, using zero extensions where
appropriate. Define
\[
 \|u\|_{\cH^{s+\ln}}^2
 =\|u\|_2^2+c_{n,s}\iint_{|x-y|<1}
 \frac{|u(x)-u(y)|^2\ln(1/|x-y|)}{|x-y|^{n+2s}}\,dx\,dy.
\]
The associated Dirichlet energy spaces are
\[
 \cH^{s+\ln}(\R^n)
 =\{u\in L^2(\R^n):\|u\|_{\cH^{s+\ln}}<\infty\}
\]
and
\[
 \cH_0^{s+\ln}(\Omega)
 =\{u\in\cH^{s+\ln}(\R^n):u=0\text{ a.e. in }\Omega^c\};
\]
see~\cite[Definitions~1.3 and~1.4]{CCH}.
For $u,v\in\cH^{s+\ln}(\R^n)$, define
\[
 \cE_{s+\ln}(u,v)
 =\frac12\iint_{\R^{2n}}
 (u(x)-u(y))(v(x)-v(y))K_{s+\ln}(|x-y|)\,dx\,dy.
\]
We also use the quadratic form associated with the
fractional Laplacian,
\[
 \cE_s(u,v)=\frac{c_{n,s}}2\iint_{\R^{2n}}
 \frac{(u(x)-u(y))(v(x)-v(y))}{|x-y|^{n+2s}}\,dx\,dy,
\]
which is well defined on $H^s(\R^n)$ and, in particular,
on $\cH^{s+\ln}(\R^n)$.
\emph{A function
$u\in\cH_0^{s+\ln}(\Omega)$ is called a variational
solution of~\eqref{eq:problem} if
\[
\cE_{s+\ln}(u,\varphi)=\int_\Omega f\varphi\,dx
\quad\text{for every }\varphi\in\cH_0^{s+\ln}(\Omega).
\]}

Firstly, we provide a generalized Pohozaev identity for the variational
solution of~\eqref{eq:problem}. To this end, we introduce some  notation. For $R>e(1+\diam(\Omega))$, set
\[
 \rho_{s,R}(t)=\frac{t^s}{\sqrt{\ln(R/t)}},
 \qquad 0<t<R.
\]
By~\cite[Theorems~1.1 and~1.2 and Proposition~3.3]{CCHBoundary},
every variational solution of~\eqref{eq:problem}
with bounded right-hand side is bounded, and
$u/\rho_{s,R}(\delta)$ admits a continuous extension
to $\overline\Omega$. We denote its boundary trace by
\begin{equation}\label{eq:trace}
 c_u(z)=\lim_{\Omega\ni x\to z}
 \frac{u(x)}{\rho_{s,R}(\delta(x))},
 \qquad z\in\partial\Omega.
\end{equation}
This trace is independent of the choice of $R$.
Let $\eta\in C_c^\infty(\R^n)$ be radial and nonnegative,
with support in $B_1$ and $\int_{\R^n}\eta=1$, where $B_1$ is the unit ball
centered at zero. For $\eps>0$, set
$$\eta_\eps(x)=\eps^{-n}\eta(x/\eps),\quad \kappa=\eta*\eta\quad {\rm and}
\quad \kappa_\eps(x)=\eps^{-n}\kappa(x/\eps),$$
where $*$ denotes convolution on $\R^n$.
For a vector field $X\in C^1(\R^n;\R^n)$ with
$\|DX\|_\infty<\infty$, define, for $x\ne y$,
\begin{equation}\label{eq:DX}
 \begin{aligned}
 D_X(x,y)
 ={}&(\diver X(x)+\diver X(y))K_{s+\ln}(|x-y|)\\
 &+K_{s+\ln}'(|x-y|)
 \frac{(x-y)\cdot(X(x)-X(y))}{|x-y|}.
 \end{aligned}
\end{equation}
The boundedness of $DX$ ensures that $X$ has at most
linear growth. Our main result establishes the integral
identity associated with $X$ and gives sufficient
conditions under which the regularized gradient integral
can be replaced by the usual one.

\begin{theorem}
\label{thm:vector}
Let
$u\in\cH_0^{s+\ln}(\Omega)$ be a variational solution
of~\eqref{eq:problem} and $f\in L^\infty(\Omega)$. Then for every $X\in C^1(\R^n;\R^n)$ with
 $\|DX\|_\infty<\infty$, 
 \begin{equation}\label{eq:vector}
 \begin{aligned}
\lim_{\eps \to0^+}\int_\Omega f\,X\cdot\nabla(u*\kappa_\eps)\,dx
  ={}& -\frac14\iint_{\R^{2n}}
  |u(x)-u(y)|^2D_X(x,y)\,dx\,dy\\
  &\qquad\qquad\quad   -\Gamma(1+s)^2\int_{\partial\Omega}
  c_u^2X\cdot\nu\,d\sigma.
 \end{aligned}
 \end{equation}
  If  we further assume  that $u\in W^{1,1}(\R^n)$, then the limit on the left-hand
  side of \eqref{eq:vector}  can be replaced by $\int_\Omega f\,X\cdot\nabla u\,dx$.

\end{theorem}


 Note that  the Fourier symbol
$|\xi|^{2s}\ln|\xi|^2$ changes sign, so the square-root argument used for the fractional Laplacian in~\cite{RS2014P}  cannot be applied  directly. Moreover, the boundary term must be computed using the logarithmically corrected decay of $u$.
To this end, we establish the exterior asymptotic
\[
 \lim_{t\to 0^+}
 \frac{t^s}{\sqrt{\ln(1/t)}}
 (-\Delta)^{s+\ln}u(z+t\nu(z))
 =-\frac{2\Gamma(1+s)}{\Gamma(1-s)}c_u(z),
\]
uniformly for $z\in\partial\Omega$, and prove that
the full-space distribution $(-\Delta)^{s+\ln}u$
is represented by an $L^1(\R^n)$ function, with no
additional distribution supported on $\partial\Omega$.
This allows us to convolve the equation on $\R^n$
and apply the identity obtained by differentiating
the quadratic form under the change of variables
$x\mapsto x+tX(x)$.
The boundary term in~\eqref{eq:vector} then follows
from the exterior asymptotic, the rescaled gradient
of the mollified zero extension and a one-dimensional
beta integral. 

Taking particular vector fields in Theorem~\ref{thm:vector}  leads  to some useful
Pohozaev identities.

\begin{corollary}
\label{cor:pohozaev}
$(i)$ Under the assumptions of Theorem~\ref{thm:vector},
\begin{equation}\label{eq:pohozaev-reg}
 \begin{aligned}
 \lim_{\eps \to0^+}\int_\Omega
  f\,x\cdot\nabla(u*\kappa_\eps)\,dx
 =&\frac{2s-n}{2}\int_\Omega uf\,dx+\cE_s(u,u)
 -\Gamma(1+s)^2\int_{\partial\Omega}
 c_u^2(x\cdot\nu)\,d\sigma.
 \end{aligned}
\end{equation}
If $u\in W^{1,1}(\R^n)$, then 
$\displaystyle \lim_{\eps \to0^+}\int_\Omega
  f\,x\cdot\nabla(u*\kappa_\eps)\,dx$ can be  replaced by $\int_\Omega   f(x)\,x\cdot\nabla u\,dx$.\smallskip

$(ii)$ Let $u,v\in\cH_0^{s+\ln}(\Omega)$ be variational
solutions of
$(-\Delta)^{s+\ln}u=f_1$ and
$(-\Delta)^{s+\ln}v=f_2$ in $\Omega$, respectively,
with $f_1,f_2\in L^\infty(\Omega)$.
Then, for every $i\in\{1,\ldots,n\}$,
\begin{equation}\label{eq:ibp}
 \begin{aligned}
\lim_{\eps \to0^+}\int_\Omega
\big(f_1\,\partial_i(v*\kappa_\eps)
+f_2\,\partial_i(u*\kappa_\eps)\big)\,dx
 =-2\Gamma(1+s)^2\int_{\partial\Omega}
 c_uc_v\nu_i\,d\sigma.
 \end{aligned}
\end{equation}
If assume more that $u,v\in W^{1,1}(\R^n)$,  
$$\int_\Omega(f_1\partial_i v+f_2\partial_i u)\,dx=-2\Gamma(1+s)^2\int_{\partial\Omega}
 c_uc_v\nu_i\,d\sigma.$$
\end{corollary}


Note that  part $(i)$ and $(ii)$ follow  from  \eqref{eq:vector} by taking  $X(x)=x$ and $X=e_i$, respectively.     In particular,  part $(ii)$  is  the  integration by parts formula for the  fractional-logarithmic Laplacian and,  unlike the dilation identity, it contains no additional
fractional energy term. For arbitrary bounded data,
\eqref{eq:ibp} establishes the convergence of the sum
of the two regularized integrals, without requiring
their separate convergence. 

Furthermore, from Proposition~\ref{prop:gradient} below, we can obtain that 
 any  variational solution
of~\eqref{eq:problem} belongs to $W^{1,1}(\R^n)$ if either $s\in[\frac12,1)$ or   $f\in W^{1,\infty}(\Omega)$.

\subsection{Applications to semilinear equations and eigenfunctions}

An important  application  of the Pohozaev identity is to determine 
 whether  the semilinear  equation has nonzero solutions. We first extend Theorem~\ref{thm:vector} to the semilinear equation 
\begin{equation}\label{eq:semilinear-problem}
(-\Delta)^{s+\ln}u=g(x,u)\quad\text{for }u\in   \cH_0^{s+\ln}(\Omega), 
\end{equation}
where $g:\Omega\times \R\to\R$  is  locally Lipschitz  continuous. Here $u$ is a weak solution of \eqref{eq:semilinear-problem}   if
$$\cE_{s+\ln}(u,\varphi)=\int_\Omega g(x,u)\varphi\,dx\quad \text{
for every $\varphi\in\cH_0^{s+\ln}(\Omega)$.}$$

\begin{theorem}
\label{cor:semilinear}
Let $g$ be of class $C^1$ on a
neighborhood of $\overline\Omega\times\R$ and 
$G(x,t)=\int_0^tg(x,a)\,da$.
If $u\in\cH_0^{s+\ln}(\Omega)\cap L^\infty(\Omega)$
is a weak solution of \eqref{eq:semilinear-problem}, 
 then
\begin{equation}\label{poh-semi-2}
\begin{aligned}
 \Gamma(1+s)^2\int_{\partial\Omega}
 c_u^2(x\cdot\nu)\,d\sigma
 ={}&\frac{2s-n}{2}\int_\Omega ug(x,u)\,dx
 +n\int_\Omega G(x,u)\,dx\\
 &\qquad\quad  +\int_\Omega x\cdot\nabla_xG(x,u)\,dx
 +\cE_s(u,u).
 \end{aligned}
\end{equation}
 In particular, $(a)$ if $g$  does not depend on $x$, i.e. $g(x,t)=g(t)$,   
then \eqref{poh-semi-2} reduces to
\begin{equation}\label{eq:semilinear}
 \begin{aligned}
 \Gamma(1+s)^2\int_{\partial\Omega}
 c_u^2(x\cdot\nu)\,d\sigma
 ={}&\frac{2s-n}{2}\int_\Omega ug(u)\,dx
 +n\int_\Omega G(u)\,dx+\cE_s(u,u).
 \end{aligned}
\end{equation}
$(b)$ If $g(x,t)=\lambda t$, then \eqref{poh-semi-2} reduces to
\begin{equation}\label{eq:eigen}
 \Gamma(1+s)^2\int_{\partial\Omega}
 c_u^2(x\cdot\nu)\,d\sigma
 =s\lambda\|u\|_2^2+\cE_s(u,u)
\end{equation}
with
\[
 \int_{\partial\Omega}c_u^2\nu\,d\sigma=0.
\]
\end{theorem}

Finally, we apply our Pohozaev identity to show the Liouville theorem for  the  semilinear equation \eqref{eq:semilinear-problem}
when 
$g(t)=|t|^{p-2}t$ in the case that $n>2s$ and $p>2n/(n-2s)$.
Note that when $p=2n/(n-2s)$, the Liouville theorem  cannot be derived 
 from \eqref{eq:semilinear} because of  the remaining term
$\cE_s(u,u)$. In the supercritical case, we will show the nonexistence results in sufficiently small domains. To this end, we introduce some  notation. Let $D\subset\R^n$ be a nonempty bounded open set
with $C^{1,1}$ boundary, and denote by
$\lambda_{1,s}^{\rm frac}(D)$ the first restricted
Dirichlet eigenvalue of $(-\Delta)^s$ on $D$, namely,
\[
 \lambda_{1,s}^{\rm frac}(D)
 =\inf_{\substack{w\in H^s(\R^n)\setminus\{0\}\\
                 w=0\ {\rm a.e.\ in}\ D^c}}
 \frac{\cE_s(w,w)}{\|w\|_2^2}.
\]

\begin{theorem}
\label{cor:nonexistence}
  Assume that $g(t)=|t|^{p-2}t$ with $n>2s$, $p>2n/(n-2s)$,
$x\cdot\nu(x)\geq0$ on $\partial D$, where $\nu$ denotes the exterior unit normal to $\partial D$, and $\Omega=rD$ with
\[
r\in\Big(0,
 \exp\Big[-\frac12
 \big(\frac1{es\lambda_{1,s}^{\rm frac}(D)}
 +\frac1{a_p}\big)\Big]\, \Big),
\]
where $a_p=\frac{n-2s}2-\frac{n}p>0$.

Let $u\in \cH_0^{s+\ln}(\Omega) \cap L^\infty(\Omega)$ be a weak solution of \eqref{eq:semilinear-problem},
then $u=0$ in $\R^n$.\smallskip

\end{theorem}

The restriction on $r$ ensures that
$a_p\cE_{s+\ln}(u,u)>\cE_s(u,u)$ for every nonzero
$u\in\cH_0^{s+\ln}(rD)$. Note that 
 the Liouville theorem for the supercritical equation holds in a small star-shaped domain, by the smallness of $r$. Conversely, 
\eqref{eq:semilinear} and the nonnegativity of
the boundary term imply
$a_p\cE_{s+\ln}(u,u)\leq\cE_s(u,u)$ for every bounded
variational solution of \eqref{eq:semilinear-problem}.
This gives the contradiction.
The result does not require the solution to be
nonnegative, but it does not cover the critical
exponent or arbitrary dilates of $D$.

\medskip
\noindent\textbf{Organization of the paper.}
Section~\ref{sec:prelim} establishes the exterior
asymptotic and the full-space distributional equation.
Section~\ref{sec:identity} proves the generalized
Pohozaev identity and the gradient integrability in
Theorem~\ref{thm:vector}.
Section~\ref{sec:applications} contains the proofs
of the corollaries.\medskip

\section{ Preliminaries}
\label{sec:prelim}

In this section, we recall the Fourier representations of the
quadratic forms and the boundary estimates established
in~\cite{CCHBoundary}. We then compute the leading exterior
asymptotic of $(-\Delta)^{s+\ln}u$ and show that its
distributional image on $\R^n$ is represented by an
$L^1$ function, with no additional distribution supported
on $\partial\Omega$. These results allow us to convolve
the full-space equation and compute the boundary term
in the generalized Pohozaev identity in Section~\ref{sec:identity}.

\subsection{Quadratic forms and the boundary trace}

Throughout the paper, all functions are real-valued unless
otherwise stated. We write $B_r(x)=\{y\in\R^n:|y-x|<r\}$,
$B_r=B_r(0)$ and $t_+=\max\{t,0\}$.
Unless otherwise specified, all integrals and $L^p$ norms
are taken over $\R^n$, using zero extensions where appropriate.
For positive quantities $a$ and $b$, we write $a\asymp b$
if $C^{-1}b\leq a\leq Cb$ for some constant $C\geq1$,
and $a\sim b$ if $a/b\to1$ in the stated limit.
The constant $C>0$ may vary from line to line, and its
dependence is specified when relevant. No uniformity
as $s \to0^+$ or $s\uparrow1$ is asserted.

For $r>0$, set $k_s(r)=(1+|\ln r|)r^{-n-2s}$.
The explicit expression for $K_{s+\ln}$ gives
\begin{equation}\label{eq:kernel-bound}
 |K_{s+\ln}(r)|+r|K_{s+\ln}'(r)|\leq Ck_s(r).
\end{equation}
By the definition of $\cH^{s+\ln}(\R^n)$, for every
$u\in\cH^{s+\ln}(\R^n)$,
\[
 \iint_{\R^{2n}}|u(x)-u(y)|^2k_s(|x-y|)\,dx\,dy
 \leq C\|u\|_{\cH^{s+\ln}}^2.
\]
Indeed, for $0<r<e^{-1}$, we have
$1+|\ln r|\leq2\ln(1/r)$, while
$\int_{|h|\geq e^{-1}}k_s(|h|)\,dh<\infty$.
The estimate on the latter region follows from
$\|u(\cdot+h)-u\|_2\leq2\|u\|_2$.
In particular, $\cH^{s+\ln}(\R^n)$ is continuously embedded
in $H^s(\R^n)$, and the quadratic forms $\cE_s$ and
$\cE_{s+\ln}$ are absolutely convergent on
$\cH^{s+\ln}(\R^n)\times\cH^{s+\ln}(\R^n)$.

For $u,v\in\cH^{s+\ln}(\R^n)$, the Fourier representations
of these forms are
\[
 \cE_s(u,v)=\int_{\R^n}|\xi|^{2s}
 \widehat u(\xi)\overline{\widehat v(\xi)}\,d\xi
\]
and
\[
 \cE_{s+\ln}(u,v)=\int_{\R^n}|\xi|^{2s}\ln|\xi|^2
 \widehat u(\xi)\overline{\widehat v(\xi)}\,d\xi.
\]
The first identity follows from~\cite[Proposition~3.4]{DNP},
and the second from the Fourier multiplier representation
in~\cite[Theorem~1.1(iii)]{CCH}.
More precisely, applying Plancherel's theorem to the differences
$u(\cdot+h)-u$ and $v(\cdot+h)-v$ gives
\[
 \int_{\R^n}(u(x+h)-u(x))(v(x+h)-v(x))\,dx
 =\int_{\R^n}|e^{ih\cdot\xi}-1|^2
 \widehat u(\xi)\overline{\widehat v(\xi)}\,d\xi.
\]
The preceding weighted energy estimate and the
Cauchy--Schwarz inequality justify the integration with
respect to $h$ and the interchange of integrals.

Consequently, for every $\varphi\in C_c^\infty(\R^n)$,
\[
 \langle(-\Delta)^{s+\ln}u,\varphi\rangle
 =\cE_{s+\ln}(u,\varphi)
 =\int_{\R^n}u(-\Delta)^{s+\ln}\varphi\,dx,
\]
where $\langle\cdot,\cdot\rangle$ denotes the distributional
pairing. The last integral is absolutely convergent.
Indeed, symmetric second differences give the boundedness of
$(-\Delta)^{s+\ln}\varphi$, while~\eqref{eq:kernel-bound}
gives $|(-\Delta)^{s+\ln}\varphi(x)|\leq C_\varphi k_s(|x|)$
for sufficiently large $|x|$.
Thus every variational solution of~\eqref{eq:problem}
satisfies the equation in the distributional sense in $\Omega$.
Taking $u$ itself as a test function also gives
$\cE_{s+\ln}(u,u)=\int_\Omega uf\,dx$.

We next record the boundary coordinates used in the exterior
integrals. Let $d$ be the signed distance to $\partial\Omega$,
positive in $\Omega$, defined by
$d(x)=\dist(x,\Omega^c)-\dist(x,\Omega)$, and set
$\delta_0=d_+=\dist(\cdot,\Omega^c)$.
Since $\partial\Omega$ is compact and of class $C^{1,1}$,
there exists $r_0>0$ such that $d\in C^{1,1}(\{|d|<r_0\})$
and the nearest-point projection $\pi$ is uniquely defined
on this neighborhood. The map
\[
 \partial\Omega\times(-r_0,r_0)\ni(z,t)
 \longmapsto z+t\nu(z)\in\{|d|<r_0\}
\]
is bi-Lipschitz, with Jacobian $J(z,t)=1+O(|t|)$
relative to $d\sigma(z)\,dt$, uniformly for almost every
$(z,t)$. Moreover, $d(z+t\nu(z))=-t$ and
$\pi(z+t\nu(z))=z$; see~\cite[Section~6,
(6.7)--(6.11) and Lemma~6.6]{DFW2021}.
In particular, $|\{x\in\R^n:|d(x)|<t\}|\leq Ct$
for sufficiently small $t>0$.
When $n=1$, the boundary consists of finitely many endpoints,
and the corresponding coordinate maps are translations
or reflections with Jacobian one.

Finally, we specify the boundary regularity estimates needed
in the proof of the Pohozaev identity.
Let $u\in\cH_0^{s+\ln}(\Omega)$ be a variational solution
of~\eqref{eq:problem} with $f\in L^\infty(\Omega)$, and set
$\mathcal A_u=\|u\|_2+\|f\|_{L^\infty(\Omega)}$.
By~\cite[Theorems~1.1 and~1.2]{CCHBoundary},
$\|u\|_\infty\leq C\mathcal A_u$ and, for a.e. $x\in\Omega$,
\begin{equation}\label{eq:trace-decay}
 |u(x)|\leq C\mathcal A_u\rho_{s,R}(\delta(x)).
\end{equation}
Moreover, the boundary trace $c_u$ defined in~\eqref{eq:trace}
belongs to $C(\partial\Omega)$ and satisfies
\begin{equation}\label{eq:trace-input}
 \lim_{h \to0^+}\operatorname*{ess\,sup}_{\substack{
 x\in\Omega\\0<\delta(x)<h}}
 \left|\frac{u(x)}{\rho_{s,R}(\delta(x))}
 -c_u(\pi(x))\right|=0.
\end{equation}
Indeed, let $\Phi_s$ denote the boundary factor constructed
in~\cite{CCHBoundary}. By Theorem~1.1 of that paper,
$u/\Phi_s(\delta)$ extends continuously to a closed
boundary collar, while Proposition~3.3 gives
$\Phi_s(t)/\rho_{s,R}(t)\to1$ as $t \to0^+$.
The uniform continuity of the corrected quotient on the
compact collar therefore yields~\eqref{eq:trace-input}.
Since $\rho_{s,R_1}(t)/\rho_{s,R_2}(t)\to1$ as $t \to0^+$
for any $R_1,R_2>0$, the boundary trace is independent of $R$.
In what follows, we use only the boundedness of $u$,
the decay estimate~\eqref{eq:trace-decay} and the uniform
convergence~\eqref{eq:trace-input}, without requiring
the optimal modulus of continuity of the corrected quotient.

\subsection{Exterior asymptotics and the full-space equation}

Let $u\in\cH_0^{s+\ln}(\Omega)$ be a variational solution
of~\eqref{eq:problem} with $f\in L^\infty(\Omega)$.
We first compute the exterior asymptotic of
$(-\Delta)^{s+\ln}u$ and then identify its distributional
value on $\R^n$. To this end, we establish a uniform
rescaling estimate at boundary points, which will also
be used to compute the gradient of the mollified zero extension.

\begin{lemma}
\label{lem:rescaled-trace}
For each $z\in\partial\Omega$, choose an orthogonal matrix
$Q_z$ such that $Q_ze_n=-\nu(z)$, where
$e_n=(0,\ldots,0,1)$. Then, for every $M>0$,
\begin{equation}\label{eq:rescaled-trace}
 \lim_{t \to0^+}\sup_{z\in\partial\Omega}
 \left\|\frac{u(z+tQ_zY)}{\rho_{s,R}(t)}
 -c_u(z)(Y_n)_+^s\right\|_{L^\infty(B_M)}=0.
\end{equation}
Moreover, for every $\theta>0$ and every fixed
$r_1\in(0,\min\{r_0,R\})$, there exists $C_\theta>0$
such that
\begin{equation}\label{eq:ratio}
 \frac{\rho_{s,R}(at)}{\rho_{s,R}(t)}
 \leq C_\theta a^{s+\theta}
 \qquad\text{for }a\geq1,\quad 0<at\leq r_1.
\end{equation}
\end{lemma}

\begin{proof}[\textnormal{\textbf{Proof}}]
We first establish the dilation estimates for $\rho_{s,R}$.
By its definition, for $a,t>0$ with $at<R$ and $t<R$,
\[
 \frac{\rho_{s,R}(at)}{\rho_{s,R}(t)}
 =a^s\left(1+\frac{\ln a}{\ln(R/(at))}\right)^{1/2}.
\]
If $a\geq1$ and $at\leq r_1$, the square-root factor
is bounded by $C(1+\ln a)^{1/2}\leq C_\theta a^\theta$,
which proves~\eqref{eq:ratio}. If $0<a\leq1$, then
$\rho_{s,R}(at)/\rho_{s,R}(t)\leq a^s$.
Setting $\rho_{s,R}(0)=0$, we obtain, for every $M>0$,
\[
 \lim_{t \to0^+}\sup_{0\leq a\leq M}
 \left|\frac{\rho_{s,R}(at)}{\rho_{s,R}(t)}-a^s\right|=0.
\]
Indeed, the convergence is uniform on compact subintervals
of $(0,\infty)$ by the explicit ratio, while both terms
are bounded by $a^s$ near zero.

Since $d$ is of class $C^{1,1}$ near $\partial\Omega$
and $\nabla d(z)=-\nu(z)$, Taylor's formula gives
\[
 d(z+tQ_zY)=tY_n+O(t^2|Y|^2),
\]
uniformly for $z\in\partial\Omega$ and $Y\in B_M$
as $t \to0^+$. Setting
$a_{z,t}(Y)=\delta_0(z+tQ_zY)/t$, we therefore have
\[
 a_{z,t}(Y)=(Y_n)_++O(t|Y|^2)
\]
uniformly on the same set. Moreover,
$0\leq a_{z,t}(Y)\leq|Y|\leq M$, since
$\delta_0(z)=0$ and $\delta_0$ is $1$-Lipschitz.

For $Y\in B_M$ such that $x=z+tQ_zY\in\Omega$,
we have $\delta(x)\leq tM$ and $|\pi(x)-z|\leq2tM$.
By~\eqref{eq:trace-input} and the uniform continuity
of $c_u$ on $\partial\Omega$, it follows that
\[
 \frac{u(z+tQ_zY)}{\rho_{s,R}(ta_{z,t}(Y))}
 =c_u(z)+o(1)
\]
in essential supremum on this set, uniformly in
$z\in\partial\Omega$. Consequently,
\[
 \frac{u(z+tQ_zY)}{\rho_{s,R}(t)}
 =\bigl(c_u(z)+o(1)\bigr)
 \frac{\rho_{s,R}(ta_{z,t}(Y))}{\rho_{s,R}(t)}.
\]
By the uniform dilation limit proved above and the uniform
convergence of $a_{z,t}$ to $(Y_n)_+$, the right-hand side
converges to $c_u(z)(Y_n)_+^s$ uniformly in essential
supremum. On the remaining part of $B_M$, both
$u(z+tQ_zY)$ and $a_{z,t}(Y)$ vanish almost everywhere.
The same uniform dilation limit thus applies there,
which completes the proof of~\eqref{eq:rescaled-trace}.
\end{proof}

For $x\in\R^n\setminus\overline\Omega$, define
\begin{equation}\label{eq:exterior-g}
 {\bf g}_u(x)=-\int_\Omega u(y)K_{s+\ln}(|x-y|)\,dy.
\end{equation}
The integral is absolutely convergent since
$\dist(x,\Omega)>0$. For every
$\varphi\in C_c^\infty(\R^n\setminus\overline\Omega)$,
the zero-exterior condition, the kernel representation
and Fubini's theorem give
\[
 \langle(-\Delta)^{s+\ln}u,\varphi\rangle
 =\int_{\R^n\setminus\overline\Omega}{\bf g}_u\varphi\,dx.
\]
The following proposition determines the leading term of
${\bf g}_u$ near $\partial\Omega$. Its coefficient will enter
the boundary integral in the Pohozaev identity.

\begin{proposition}
\label{prop:exterior}
Uniformly for $z\in\partial\Omega$,
\begin{equation}\label{eq:exterior-limit}
 \lim_{t \to0^+}
 \frac{t^s}{\sqrt{\ln(1/t)}}{\bf g}_u(z+t\nu(z))
 =-\frac{2\Gamma(1+s)}{\Gamma(1-s)}c_u(z).
\end{equation}
In particular, there exist $r_1>0$ and $C>0$ such that,
for every $z\in\partial\Omega$ and $0<t<r_1$,
\[
 |{\bf g}_u(z+t\nu(z))|\leq Ct^{-s}\sqrt{\ln(1/t)}.
\]
Moreover, ${\bf g}_u\in L^1(\R^n\setminus\overline\Omega)$.
\end{proposition}

\begin{proof}[\textnormal{\textbf{Proof}}]
 {\it Step 1: Rescaling the exterior integral.}
Fix $r_1\in(0,\min\{r_0,e^{-1},R\})$ and, for
$0<t<r_1/2$, set $\ell_t=\ln(1/t)$ and
$v_{z,t}(Y)=u(z+tQ_zY)/\rho_{s,R}(t)$, where $Q_z$
is chosen as in Lemma~\ref{lem:rescaled-trace}.
Changing variables $y=z+tQ_zY$ in~\eqref{eq:exterior-g}
and using $Q_ze_n=-\nu(z)$, we obtain
\begin{equation}\label{eq:scaled-g}
 \frac{t^{2s}{\bf g}_u(z+t\nu(z))}{\ell_t\rho_{s,R}(t)}
 =-c_{n,s}\int_{\R^n}v_{z,t}(Y)
 \left(2+\frac{b_{n,s}-2\ln|Y+e_n|}{\ell_t}\right)
 \frac{dY}{|Y+e_n|^{n+2s}}.
\end{equation}
Since $\dist(z+t\nu(z),\Omega)=t$, the function $v_{z,t}$
vanishes a.e. on $B_1(-e_n)$. Thus the integral in
\eqref{eq:scaled-g} has no singularity at $-e_n$.
By~\eqref{eq:rescaled-trace}, for every fixed $M>0$,
the integrand converges in $L^1(B_M)$ to
$2c_u(z)(Y_n)_+^s|Y+e_n|^{-n-2s}$, uniformly in
$z\in\partial\Omega$. Indeed, both integrands vanish
on $B_1(-e_n)$, and on its complement in $B_M$
the kernel factors are uniformly bounded and converge uniformly.\smallskip

 {\it Step 2: Control of the tails.}
Fix $\theta\in(0,s)$. Since $\delta_0$ is $1$-Lipschitz
and vanishes on $\partial\Omega$, we have
$\delta_0(z+tQ_zY)\leq t|Y|$.
Using the monotonicity of $\rho_{s,R}$, the boundary
decay estimate~\eqref{eq:trace-decay} and the dilation
estimate~\eqref{eq:ratio}, we obtain
\[
 |v_{z,t}(Y)|\leq C(1+|Y|)^{s+\theta}
 \qquad\text{for a.e. }Y\in B_{r_1/t}.
\]
For $|Y|\leq1$, we used
$\rho_{s,R}(t|Y|)/\rho_{s,R}(t)\leq|Y|^s$,
as established in the proof of
Lemma~\ref{lem:rescaled-trace}.

For $M\geq2$ and $t$ sufficiently small that $Mt<r_1$,
the absolute integral in~\eqref{eq:scaled-g} over
$\{M<|Y|\leq r_1/t\}$ is bounded by
\[
 C\int_M^\infty r^{-1-s+\theta}(1+\ln r)\,dr.
\]
Here we used $|Y+e_n|\asymp|Y|$ for $|Y|\geq2$
and $\ell_t\geq1$. Since $\theta<s$, this bound
tends to zero as $M\to\infty$.

On $\{|Y|>r_1/t\}$, the global boundedness of $u$ gives
$|v_{z,t}(Y)|\leq\|u\|_\infty/\rho_{s,R}(t)$.
Consequently, the absolute integral over this region
is bounded by
\[
 \frac{C}{\rho_{s,R}(t)}
 \int_{r_1/t}^\infty r^{-1-2s}(1+\ln r)\,dr
 \leq Ct^s\ell_t^{3/2}\longrightarrow0.
\]
Both tail estimates are independent of $z$.
Combining them with the local convergence in Step~1,
we conclude that, uniformly for $z\in\partial\Omega$,
\[
 \lim_{t \to0^+}
 \frac{t^{2s}{\bf g}_u(z+t\nu(z))}{\ell_t\rho_{s,R}(t)}
 =-2c_u(z)c_{n,s}\int_{\{Y_n>0\}}
 \frac{Y_n^s}{|Y+e_n|^{n+2s}}\,dY.
\]\smallskip

 {\it Step 3: Evaluation of the constant and integrability.}
Writing $Y=(Y',a)$ with $Y'\in\R^{n-1}$ and $a>0$,
we first integrate in the tangential variables.
For $n\geq2$, radial integration and the beta formula give
\[
 \int_{\R^{n-1}}
 \frac{dY'}{(|Y'|^2+(1+a)^2)^{(n+2s)/2}}
 =\frac{\pi^{(n-1)/2}\Gamma(s+1/2)}
 {\Gamma(n/2+s)}(1+a)^{-1-2s}.
\]
Multiplying by $c_{n,s}$, we obtain
\[
 c_{n,s}\int_{\R^{n-1}}
 \frac{dY'}{(|Y'|^2+(1+a)^2)^{(n+2s)/2}}
 =c_{1,s}(1+a)^{-1-2s}.
\]
For $n=1$, no tangential integration is needed.

Let $\mathrm B(a,b)=\int_0^1\tau^{a-1}(1-\tau)^{b-1}
\,d\tau$ denote the beta function for $a,b>0$.
By~\cite[(5.12.1) and (5.12.3)]{NISTDLMF},
\[
 c_{n,s}\int_{\{Y_n>0\}}
 \frac{Y_n^s}{|Y+e_n|^{n+2s}}\,dY
 =c_{1,s}\int_0^\infty\frac{a^s}{(1+a)^{1+2s}}\,da
 =c_{1,s}\mathrm B(1+s,s).
\]
The duplication formula for the gamma
function~\cite[(5.5.5)]{NISTDLMF} gives
$c_{1,s}=\Gamma(1+2s)/(\Gamma(s)\Gamma(1-s))$.
Hence
\[
 c_{1,s}\mathrm B(1+s,s)
 =\frac{\Gamma(1+2s)}{\Gamma(s)\Gamma(1-s)}
 \frac{\Gamma(1+s)\Gamma(s)}{\Gamma(1+2s)}
 =\frac{\Gamma(1+s)}{\Gamma(1-s)}.
\]
Since
$t^{2s}/(\ell_t\rho_{s,R}(t))\sim t^s/\sqrt{\ell_t}$,
the uniform limit obtained in Step~2 proves
\eqref{eq:exterior-limit}.

By the boundedness of $c_u$ on $\partial\Omega$,
after decreasing $r_1$ if necessary, we have
$|{\bf g}_u(z+t\nu(z))|\leq Ct^{-s}\sqrt{\ln(1/t)}$
for every $z\in\partial\Omega$ and $0<t<r_1$.
Using the normal coordinates introduced in
Section~\ref{sec:prelim}, we obtain
\[
 \int_{\{x\in\Omega^c:0<\dist(x,\Omega)<r_1\}}
 |{\bf g}_u(x)|\,dx
 \leq C\int_0^{r_1}t^{-s}\sqrt{\ln(1/t)}\,dt<\infty,
\]
where the last inequality follows from $s<1$.
On the remaining exterior region, Fubini's theorem
and~\eqref{eq:kernel-bound} give
\[
 \int_{\{\dist(x,\Omega)\geq r_1\}}|{\bf g}_u(x)|\,dx
 \leq\|u\|_1\int_{|h|\geq r_1}|K_{s+\ln}(|h|)|\,dh
 <\infty.
\]
Therefore ${\bf g}_u\in L^1(\R^n\setminus\overline\Omega)$,
and the proof is complete.
\end{proof}

By Proposition~\ref{prop:exterior}, the distribution
$(-\Delta)^{s+\ln}u$ is represented by integrable functions
on $\Omega$ and $\R^n\setminus\overline\Omega$, respectively.
To convolve the equation on $\R^n$, we need to exclude
an additional distribution supported on $\partial\Omega$.

\begin{lemma}
\label{lem:global-equation}
Extending ${\bf g}_u$ by zero on $\overline\Omega$, we have
\begin{equation}\label{eq:global-equation}
 (-\Delta)^{s+\ln}u=f\mathbf1_\Omega+{\bf g}_u
 \qquad\text{in }\mathcal D'(\R^n),
\end{equation}
where $\mathbf1_\Omega$ denotes the indicator function
of $\Omega$ and $\mathcal D'(\R^n)$ is the space of
distributions. Moreover,
$f\mathbf1_\Omega+{\bf g}_u\in L^1(\R^n)$.
\end{lemma}

\begin{proof}[\textnormal{\textbf{Proof}}]
 {\it Step 1: Estimates in a shrinking boundary collar.}
Fix $\varphi\in C_c^\infty(\R^n)$ and, for sufficiently
small $\eps>0$, set
\[
 \vartheta_\eps
 =\eta_{\eps/4}*
 \mathbf1_{\{x\in\R^n:\delta(x)<3\eps/2\}},
 \qquad
 \psi_\eps=\varphi\vartheta_\eps.
\]
Since $\delta$ is $1$-Lipschitz, we have
$0\leq\vartheta_\eps\leq1$, with $\vartheta_\eps=1$
on $\{\delta\leq\eps\}$ and $\vartheta_\eps=0$
on $\{\delta\geq2\eps\}$. Moreover,
$\|\nabla^j\vartheta_\eps\|_\infty\leq C_j\eps^{-j}$
for $j=1,2$. Thus $\psi_\eps\in C_c^\infty(\R^n)$,
$|\supp\psi_\eps|\leq C\eps$, and
$\|\psi_\eps\|_\infty+\eps^2\|\nabla^2\psi_\eps\|_\infty
\leq C$.

Using symmetric second differences and the kernel
bound~\eqref{eq:kernel-bound}, we obtain
\begin{align*}
 \|(-\Delta)^{s+\ln}\psi_\eps\|_\infty
 &\leq C\int_0^\infty
 \min\{\eps^{-2}r^2,1\}(1+|\ln r|)r^{-1-2s}\,dr\\
 &\leq C\eps^{-2s}\ln(1/\eps).
\end{align*}
The last inequality follows by splitting the integral
at $\eps$ and $1$, using $0<s<1$.
By the zero-exterior condition and the distributional
pairing established above,
\[
 \langle(-\Delta)^{s+\ln}u,\psi_\eps\rangle
 =\int_\Omega u(-\Delta)^{s+\ln}\psi_\eps\,dx.
\]
Combining the preceding operator estimate with
the boundary decay~\eqref{eq:trace-decay} and the
boundary-layer volume estimate, we obtain
\begin{align*}
 \int_{\Omega\cap\{\delta<4\eps\}}
 |u(-\Delta)^{s+\ln}\psi_\eps|\,dx
 &\leq C\eps^{1-2s}\rho_{s,R}(4\eps)\ln(1/\eps)\\
 &\leq C\eps^{1-s}\sqrt{\ln(1/\eps)}.
\end{align*}

For $x\in\Omega$ with $\delta(x)\geq4\eps$, we have
$\psi_\eps(x)=0$ and hence
\[
 (-\Delta)^{s+\ln}\psi_\eps(x)
 =-\int_{\R^n}\psi_\eps(y)K_{s+\ln}(|x-y|)\,dy.
\]
For every $y\in\supp\psi_\eps$, the Lipschitz continuity
of $\delta$ gives
$|x-y|\geq\delta(x)-2\eps\geq2\eps$ and
$\delta(x)\leq2|x-y|$.
Consequently, by~\eqref{eq:trace-decay}, for a.e.
$x\in\Omega$ with $\delta(x)\geq4\eps$ and
$|x-y|\leq r_1$, where $r_1>0$ is fixed and sufficiently small,
\[
 |u(x)K_{s+\ln}(|x-y|)|
 \leq C|x-y|^{-n-s}\sqrt{\ln(1/|x-y|)}.
\]
For $|x-y|\geq r_1$, we instead use the boundedness of $u$
and the integrability of $K_{s+\ln}$ away from zero.
By Fubini's theorem, radial integration and
$|\supp\psi_\eps|\leq C\eps$, it follows that
\begin{align*}
 \int_{\Omega\cap\{\delta\geq4\eps\}}
 |u(-\Delta)^{s+\ln}\psi_\eps|\,dx
 &\leq C\eps\left(
 1+\int_{2\eps}^{r_1}r^{-1-s}\sqrt{\ln(1/r)}\,dr
 \right)\\
 &\leq C\eps^{1-s}\sqrt{\ln(1/\eps)}.
\end{align*}
Combining the two estimates, we conclude that
\[
 |\langle(-\Delta)^{s+\ln}u,\psi_\eps\rangle|
 \leq C\eps^{1-s}\sqrt{\ln(1/\eps)}
 \longrightarrow0
 \qquad\text{as }\eps \to0^+,
\]
since $s<1$.\smallskip

 {\it Step 2: The distributional identity.}
By Proposition~\ref{prop:exterior}, the boundedness
of $\Omega$ and $f\in L^\infty(\Omega)$, we have
$f\mathbf1_\Omega+{\bf g}_u\in L^1(\R^n)$.
Since $\varphi-\psi_\eps=\varphi(1-\vartheta_\eps)$
vanishes in a neighborhood of $\partial\Omega$,
its restrictions to $\Omega$ and
$\R^n\setminus\overline\Omega$ are smooth compactly
supported test functions in the respective open sets.
Using the distributional equations on these two sets gives
\[
 \langle(-\Delta)^{s+\ln}u,\varphi-\psi_\eps\rangle
 =\int_{\R^n}(f\mathbf1_\Omega+{\bf g}_u)
 \varphi(1-\vartheta_\eps)\,dx.
\]
Since $\vartheta_\eps\to0$ a.e. in $\R^n$ and
$0\leq\vartheta_\eps\leq1$, dominated convergence
and Step~1 yield
\[
 \langle(-\Delta)^{s+\ln}u,\varphi\rangle
 =\int_{\R^n}(f\mathbf1_\Omega+{\bf g}_u)\varphi\,dx.
\]
As $\varphi\in C_c^\infty(\R^n)$ was arbitrary,
this proves~\eqref{eq:global-equation}.
\end{proof}

\section{Pohozaev identity for Poisson equations}
\label{sec:identity}

We first derive the full-space identity for smooth functions
and apply it to the mollified zero extension of $u$.
Using the exterior asymptotic established in
Section~\ref{sec:prelim}, we compute the boundary term
in the limit as $\eps \to0^+$. We then establish
the $W^{1,1}(\R^n)$ regularity under the conditions  of Proposition~\ref{prop:gradient} by local
Sobolev estimates and summation over boundary layers,
thereby completing the proof of the theorem.

\subsection{The regularized identity}
\label{subsec:regularized}

We first establish the identity for smooth compactly supported
functions by differentiating the quadratic form under a
change of variables. This extends the corresponding formula
for the fractional Laplacian in~\cite[Lemma~2.1]{DFW2024}
and will be applied to the mollified zero extension of $u$.

\begin{lemma}
\label{lem:smooth-identity}
Let $v\in C_c^\infty(\R^n)$ and
$X\in C^1(\R^n;\R^n)$ with $\|DX\|_\infty<\infty$.
Then
\begin{equation}\label{eq:smooth-identity}
 \int_{\R^n}(X\cdot\nabla v)(-\Delta)^{s+\ln}v\,dx
 =-\frac14\iint_{\R^{2n}}|v(x)-v(y)|^2D_X(x,y)\,dx\,dy,
\end{equation}
where $D_X$ is defined in~\eqref{eq:DX}.
Moreover, for every $x,y\in\R^n$ with $x\ne y$,
\[
 |D_X(x,y)|\leq C\|DX\|_\infty k_s(|x-y|).
\]
\end{lemma}

\begin{proof}[\textnormal{\textbf{Proof}}]
 {\it Step 1: Differentiation of the quadratic form.}
By~\eqref{eq:kernel-bound} and the estimates
$|\diver X|\leq n\|DX\|_\infty$ and
$|X(x)-X(y)|\leq\|DX\|_\infty|x-y|$,
we obtain the asserted bound for $D_X$.

For $t\in\R$ sufficiently close to zero, define
$T_t(x)=x+tX(x)$. If $|t|\|DX\|_\infty<1$, then $T_t$
is a global $C^1$ diffeomorphism. Indeed, for every
$y\in\R^n$, the equation $x=y-tX(x)$ has a unique
solution by the contraction mapping theorem, and
$DT_t=I+tDX$ is invertible. Write $S_t=T_t^{-1}$
and set $v_t=v\circ T_t$.

Since $X$ has at most linear growth, the functions $v_t$
are supported in a common compact set for all sufficiently
small $|t|$. Moreover,
\[
 \frac{v_t(x)-v(x)}{t}
 =\int_0^1 X(x)\cdot\nabla v(x+\tau tX(x))\,d\tau.
\]
Since $v\in C_c^\infty(\R^n)$ and $X\in C^1(\R^n;\R^n)$,
the difference quotient converges to $X\cdot\nabla v$
in $C^1(\R^n)$. The convergence also holds in
$\cH^{s+\ln}(\R^n)$, since the functions have a common
compact support and
$\int_0^1r^{1-2s}\ln(1/r)\,dr<\infty$.

By the continuity of $\cE_{s+\ln}$ on the energy space,
we obtain
\[
 \left.\frac{d}{dt}\cE_{s+\ln}(v_t,v_t)\right|_{t=0}
 =2\cE_{s+\ln}(v,X\cdot\nabla v).
\]
Since $X\cdot\nabla v\in C_c^1(\R^n)$, smooth approximation
in the energy norm and the distributional pairing established
in Section~\ref{sec:prelim} give
\[
 \left.\frac{d}{dt}\cE_{s+\ln}(v_t,v_t)\right|_{t=0}
 =2\int_{\R^n}(X\cdot\nabla v)(-\Delta)^{s+\ln}v\,dx.
\]\smallskip

 {\it Step 2: Differentiation after the change of variables.}
Set $j_t(x)=|\det DS_t(x)|$. Changing variables in the
quadratic form gives
\[
 \cE_{s+\ln}(v_t,v_t)
 =\frac12\iint_{\R^{2n}}|v(x)-v(y)|^2
 K_{s+\ln}(|S_t(x)-S_t(y)|)j_t(x)j_t(y)\,dx\,dy.
\]
We justify differentiation under the integral.
Since $S_t(x)+tX(S_t(x))=x$, for sufficiently small $|t|$,
we have $|S_t(x)-S_t(y)|\asymp|x-y|$ and
\[
 |(S_t(x)-S_t(y))-(x-y)|
 \leq C|t|\|DX\|_\infty|x-y|.
\]
Furthermore, $DS_t=(I+tDX\circ S_t)^{-1}$, so that
$|j_t(x)-1|\leq C|t|\|DX\|_\infty$ uniformly in
$x\in\R^n$.

Writing $r=|x-y|$, the mean value theorem and
\eqref{eq:kernel-bound} therefore yield
\[
 \left|
 \frac{K_{s+\ln}(|S_t(x)-S_t(y)|)j_t(x)j_t(y)
       -K_{s+\ln}(r)}{t}
 \right|
 \leq C\|DX\|_\infty k_s(r).
\]
After multiplication by $|v(x)-v(y)|^2$, the right-hand
side is integrable on $\R^{2n}$ by the weighted energy
estimate in Section~\ref{sec:prelim}.

Differentiating $S_t+tX\circ S_t=\mathrm{Id}$ at $t=0$
gives $\left.\partial_tS_t\right|_{t=0}=-X$, where
$\mathrm{Id}$ denotes the identity map on $\R^n$.
Consequently, for $x\ne y$,
\[
 \left.\frac{d}{dt}|S_t(x)-S_t(y)|\right|_{t=0}
 =-\frac{(x-y)\cdot(X(x)-X(y))}{|x-y|}.
\]
Moreover, the formula for $DS_t$ gives
$\left.\partial_tj_t(x)\right|_{t=0}=-\diver X(x)$.
By the definition of $D_X$ in~\eqref{eq:DX}, we obtain
\[
 \left.\frac{d}{dt}
 \bigl(K_{s+\ln}(|S_t(x)-S_t(y)|)j_t(x)j_t(y)\bigr)
 \right|_{t=0}=-D_X(x,y).
\]
The dominated convergence theorem now gives
\[
 \left.\frac{d}{dt}\cE_{s+\ln}(v_t,v_t)\right|_{t=0}
 =-\frac12\iint_{\R^{2n}}|v(x)-v(y)|^2D_X(x,y)\,dx\,dy.
\]
Combining this identity with Step~1 proves
\eqref{eq:smooth-identity}.
\end{proof}

We now apply Lemma~\ref{lem:smooth-identity} to the mollified
zero extension of $u$. Set $u_\eps=u*\eta_\eps$ and
$U_\eps=u*\kappa_\eps$. By~\eqref{eq:global-equation}
and translation invariance,
\[
 (-\Delta)^{s+\ln}u_\eps
 =(f\mathbf1_\Omega+{\bf g}_u)*\eta_\eps.
\]
For every admissible vector field $X$, define
\[
 I_\eps(X)=\int_{\R^n}(X\cdot\nabla u_\eps)
 (-\Delta)^{s+\ln}u_\eps\,dx.
\]
The following lemma transfers both convolutions to the gradient
term and separates the interior and exterior contributions
to $I_\eps(X)$.

\begin{lemma}
\label{lem:transfer}
For every admissible vector field $X$, 
\begin{equation}\label{eq:transfer}
 I_\eps(X)=\int_\Omega fX\cdot\nabla U_\eps\,dx
 +\int_{\Omega^c}{\bf g}_uX\cdot\nabla U_\eps\,dx+o(1)\quad\text{as $\eps \to0^+$.}
\end{equation}
\end{lemma}

\begin{proof}[\textnormal{\textbf{Proof}}]
Set $h=f\mathbf1_\Omega+{\bf g}_u$. By
Lemma~\ref{lem:global-equation}, $h\in L^1(\R^n)$.
For each fixed $\eps>0$, since $u_\eps\in C_c^\infty(\R^n)$,
Fubini's theorem gives
\[
 I_\eps(X)=\int_{\R^n}h(y)\int_{\R^n}
 \eta_\eps(x-y)X(x)\cdot\nabla u_\eps(x)\,dx\,dy.
\]
Using the evenness of $\eta_\eps$ and the identity
$\nabla u_\eps*\eta_\eps=\nabla U_\eps$, we obtain
\[
 I_\eps(X)=\int_{\R^n}h(y)X(y)\cdot\nabla U_\eps(y)\,dy
 +R_\eps,
\]
where
\[
 R_\eps=\int_{\R^n}h(y)\int_{\R^n}\eta_\eps(x-y)
 (X(x)-X(y))\cdot\nabla u_\eps(x)\,dx\,dy.
\]
Since $\supp\eta_\eps\subset B_\eps$,
$\|\eta_\eps\|_1=1$ and
$|X(x)-X(y)|\leq\|DX\|_\infty|x-y|$, we have
\[
 |R_\eps|\leq\|DX\|_\infty
 \int_{\R^n}|h(y)|
 \left(\eps\sup_{x\in B_\eps(y)}|\nabla u_\eps(x)|\right)\,dy.
\]

For every Lebesgue point $y$ of $u$, the identity
$\int_{\R^n}\nabla\eta_\eps\,dx=0$ gives, for $x\in B_\eps(y)$,
\[
 \nabla u_\eps(x)=\int_{\R^n}
 \nabla\eta_\eps(x-a)(u(a)-u(y))\,da.
\]
Since $\supp\nabla\eta_\eps\subset\overline B_\eps$ and
$\|\nabla\eta_\eps\|_\infty\leq C\eps^{-n-1}$, we obtain
\[
 \eps\sup_{x\in B_\eps(y)}|\nabla u_\eps(x)|
 \leq C\eps^{-n}\int_{B_{2\eps}(y)}|u(a)-u(y)|\,da
 \longrightarrow0
\]
by the Lebesgue differentiation theorem. Moreover, the
left-hand side is bounded by $C\|u\|_\infty$, independently
of $y$ and $\eps$. Since $h\in L^1(\R^n)$, the dominated
convergence theorem yields $R_\eps\to0$.
Substituting $h=f\mathbf1_\Omega+{\bf g}_u$ into the preceding
expression for $I_\eps(X)$ proves~\eqref{eq:transfer}.
\end{proof}

The following proposition computes the exterior contribution
in~\eqref{eq:transfer} and determines the coefficient of the
boundary term in the generalized Pohozaev identity.

\begin{proposition}
\label{prop:boundary}
For every admissible vector field $X$,
\begin{equation}\label{eq:boundary-integral}
 \lim_{\eps \to0^+}\int_{\Omega^c}
 {\bf g}_u(y)X(y)\cdot\nabla U_\eps(y)\,dy
 =\Gamma(1+s)^2\int_{\partial\Omega}
 c_u^2X\cdot\nu\,d\sigma.
\end{equation}
\end{proposition}

\begin{proof}[\textnormal{\textbf{Proof}}]
 {\it Step 1: Rescaling the mollified gradient.}
Since $\supp\kappa\subset B_2$ and $u=0$ in $\Omega^c$,
we have $\nabla U_\eps(y)=0$ whenever
$\dist(y,\Omega)>2\eps$. For $n\geq2$, define the
one-dimensional marginal of $\kappa$ by
$k(a)=\int_{\R^{n-1}}\kappa(w',a)\,dw'$, and take
$k=\kappa$ when $n=1$. Set
\[
 H_s(b)=\int_\R(b-a)_+^s k(a)\,da.
\]
Then $k\in C_c^\infty((-2,2))$ is even and nonnegative,
with $\int_\R k=1$. Moreover, $H_s\in C^\infty(\R)$,
since it is the convolution of a locally integrable
function with a smooth compactly supported function.
In particular, $H_s'$ is bounded on $[-2,0]$.

For each $z\in\partial\Omega$, let $Q_z$ be the orthogonal
matrix chosen in Lemma~\ref{lem:rescaled-trace}.
By the radiality of $\kappa$,
\[
 \frac{U_\eps(z+\eps Q_zY)}{\rho_{s,R}(\eps)}
 =\left(\frac{u(z+\eps Q_z\,\cdot)}
 {\rho_{s,R}(\eps)}*\kappa\right)(Y).
\]
By~\eqref{eq:rescaled-trace}, the right-hand side converges
to $c_u(z)H_s(Y_n)$ in $C^1(\overline B_2)$, uniformly
for $z\in\partial\Omega$. Indeed, the $C^1$ norm of the
difference is bounded by
\[
 C\left\|\frac{u(z+\eps Q_zY)}{\rho_{s,R}(\eps)}
 -c_u(z)(Y_n)_+^s\right\|_{L^\infty(B_5)},
\]
where $C=\|\kappa\|_1+\|\nabla\kappa\|_1$.
Since $Q_ze_n=-\nu(z)$, evaluating the rescaled gradient
at $Y=-\tau e_n$ gives
\begin{equation}\label{eq:gradient-rescaling}
 \frac{\eps}{\rho_{s,R}(\eps)}
 \nabla U_\eps(z+\eps\tau\nu(z))
 =-c_u(z)H_s'(-\tau)\nu(z)+o(1),
\end{equation}
uniformly for $z\in\partial\Omega$ and $0\leq\tau\leq2$.\smallskip

 {\it Step 2: Passage to the limit in the exterior integral.}
Write $A_s=\Gamma(1+s)/\Gamma(1-s)$. Since the exterior
integral is supported in the collar of width $2\eps$,
the normal coordinates introduced in
Section~\ref{sec:prelim} give
\begin{align*}
 &\int_{\Omega^c}{\bf g}_u X\cdot\nabla U_\eps\,dy\\
 &\quad=\int_{\partial\Omega}\int_0^2
 \eps {\bf g}_u(z+\eps\tau\nu(z))X(z+\eps\tau\nu(z))
 \cdot\nabla U_\eps(z+\eps\tau\nu(z))
 J(z,\eps\tau)\,d\tau\,d\sigma(z).
\end{align*}
Here $J(z,\eps\tau)=1+O(\eps)$ uniformly almost
everywhere for $0<\tau<2$. For each fixed $\tau>0$,
\[
 \rho_{s,R}(\eps)(\eps\tau)^{-s}
 \sqrt{\ln(1/(\eps\tau))}
 =\tau^{-s}
 \left(\frac{\ln(1/\eps)+\ln(1/\tau)}
 {\ln(R/\eps)}\right)^{1/2}
 \longrightarrow\tau^{-s}.
\]
Combining this limit with Proposition~\ref{prop:exterior}
and~\eqref{eq:gradient-rescaling}, we obtain
\begin{align*}
 &\eps {\bf g}_u(z+\eps\tau\nu(z))X(z+\eps\tau\nu(z))
 \cdot\nabla U_\eps(z+\eps\tau\nu(z))J(z,\eps\tau)\\
 &\qquad\longrightarrow
 2A_sc_u(z)^2X(z)\cdot\nu(z)\,\tau^{-s}H_s'(-\tau).
\end{align*}

To justify passage to the limit under the integral,
we use the uniform exterior bound in
Proposition~\ref{prop:exterior} and
\eqref{eq:gradient-rescaling}, which give
\[
 |{\bf g}_u(z+\eps\tau\nu(z))|
 \leq C(\eps\tau)^{-s}\sqrt{\ln(1/(\eps\tau))}
\]
and
\[
 |\nabla U_\eps(z+\eps\tau\nu(z))|
 \leq C\eps^{-1}\rho_{s,R}(\eps).
\]
Since $X$ and $J$ are uniformly bounded in the collar,
the absolute value of the integrand is bounded by
\[
 C\rho_{s,R}(\eps)(\eps\tau)^{-s}
 \sqrt{\ln(1/(\eps\tau))}
 \leq C\tau^{-s}(1+|\ln\tau|)^{1/2}.
\]
The last expression is integrable on $(0,2)$ because
$s<1$. Since $\partial\Omega$ has finite surface measure,
dominated convergence yields
\begin{equation}\label{eq:beta-reduction}
 \lim_{\eps \to0^+}\int_{\Omega^c}
 {\bf g}_uX\cdot\nabla U_\eps\,dy
 =2A_s\left(\int_0^2\tau^{-s}H_s'(-\tau)\,d\tau\right)
 \int_{\partial\Omega}c_u^2X\cdot\nu\,d\sigma.
\end{equation}\smallskip

 {\it Step 3: Evaluation of the boundary coefficient.}
Since $s>0$, the distributional derivative of $b_+^s$
is the locally integrable function $sb^{s-1}$ on $(0,\infty)$,
extended by zero on $(-\infty,0]$. Differentiating the
convolution defining $H_s$ and using the evenness of $k$,
we obtain, for $0<\tau<2$,
\[
 H_s'(-\tau)=s\int_\tau^2(a-\tau)^{s-1}k(a)\,da.
\]
By Tonelli's theorem and the substitution $\tau=at$,
\begin{align*}
 \int_0^2\tau^{-s}H_s'(-\tau)\,d\tau
 &=s\int_0^2k(a)\int_0^a
 \tau^{-s}(a-\tau)^{s-1}\,d\tau\,da\\
 &=s\mathrm B(1-s,s)\int_0^2k(a)\,da
 =\frac{s}{2}\Gamma(1-s)\Gamma(s).
\end{align*}
Here we used the beta identity~\cite[(5.12.1)]{NISTDLMF},
which applies since $0<s<1$, and $\int_0^2k(a)\,da=1/2$,
since $k$ is even and has integral one. Consequently,
\[
 2A_s\int_0^2\tau^{-s}H_s'(-\tau)\,d\tau
 =\Gamma(1+s)s\Gamma(s)=\Gamma(1+s)^2.
\]
Substituting this equality into~\eqref{eq:beta-reduction}
proves~\eqref{eq:boundary-integral}. In particular,
the boundary coefficient is independent of the choice
of the radial mollifier.
\end{proof}

\subsection{Gradient integrability and conclusion of the proof}
\label{sec:gradient}

To obtain the usual gradient integral in Theorem~\ref{thm:vector},
we establish the $W^{1,1}(\R^n)$ regularity  of Proposition~\ref{prop:gradient}.
We first prove a local Sobolev estimate for the rescaled operators,
uniformly with respect to the dilation parameter. Combining this
estimate with the boundary decay~\eqref{eq:trace-decay} and summing
over boundary layers, we obtain the desired gradient integrability.

For $\ell\geq1$, define
\[
 A_\ell=(-\Delta)^s+\frac1{2\ell}(-\Delta)^{s+\ln}.
\]
Its Fourier symbol is
$m_\ell(\xi)=|\xi|^{2s}(1+\ell^{-1}\ln|\xi|)$, with value zero
at $\xi=0$. For $x\in\R^n$ and $0<r<e^{-1}$, set
$v(Y)=u(x+rY)$ and $\ell=\ln(1/r)$. Then
\begin{equation}\label{eq:rescaling}
 A_\ell v(Y)=\frac{r^{2s}}{2\ell}
 ((-\Delta)^{s+\ln}u)(x+rY).
\end{equation}
For smooth functions, this identity follows by differentiating
the scaling identity for $(-\Delta)^t$ with respect to $t$
at $t=s$. For energy functions, the same identity follows
by changing variables in the bilinear forms and using
\[
 r^{n+2s}K_{s+\ln}(r|h|)
 =K_{s+\ln}(|h|)+2\ell c_{n,s}|h|^{-n-2s}.
\]
Thus~\eqref{eq:rescaling} holds in the distributional sense.

For $a\in\R$, we use the Sobolev space $H^a(\R^n)$ with norm
\[
 \|w\|_{H^a(\R^n)}^2
 =\int_{\R^n}\langle\xi\rangle^{2a}|\widehat w(\xi)|^2\,d\xi,
 \qquad \langle\xi\rangle=(1+|\xi|^2)^{1/2}.
\]
For a ball $B$ and $0<a<1$, we use the local norm
\[
 \|w\|_{H^a(B)}^2
 =\|w\|_{L^2(B)}^2
 +\iint_{B\times B}\frac{|w(x)-w(y)|^2}{|x-y|^{n+2a}}\,dx\,dy.
\]
The corresponding Fourier and difference norms on $\R^n$
are equivalent by~\cite[Proposition~3.4]{DNP}.
As usual, $H^0=L^2$ and $H^1=W^{1,2}$.

To estimate the contribution from large distances, set
$\omega_s(Y)=(1+\ln(1+|Y|))(1+|Y|)^{-n-2s}$.
For $h\ne0$, the kernel of $A_\ell$ is given by
\[
 J_\ell(h)=c_{n,s}|h|^{-n-2s}
 \left(1+\frac{b_{n,s}-2\ln|h|}{2\ell}\right).
\]
It follows directly from this expression that, for every
$d_0>0$ and every multi-index $\gamma$,
\[
 |\partial^\gamma J_\ell(h)|
 \leq C_{d_0,\gamma}\omega_s(h)
 \qquad\text{for }|h|\geq d_0,
\]
uniformly for $\ell\geq1$.

The following lemma provides the local Sobolev estimates
needed in the iteration to order one. The independence
of the constant from $\ell$ is essential, since
$\ell=\ln(1/r)\to\infty$ as the boundary distance tends to zero.

\begin{lemma}
\label{lem:sobolev}
Let $\ell\geq1$, $0<r_1<r_2$, $0\leq a<1$ and
$0<t\leq1$, with $t<a+1$.
Suppose that $v\in L^2(\R^n)\cap H^a(B_{r_2})$ satisfies
$A_\ell v=h$ in $B_{r_2}$ in the distributional sense.
Let $\zeta\in C_c^\infty(B_{r_2})$ be equal to one on
a neighborhood of $\overline B_{r_1}$.
If $\zeta h\in H^{t-2s}(\R^n)$, then
\begin{equation}\label{eq:sobolev-local}
 \|v\|_{H^t(B_{r_1})}\leq C\left(
 \|\zeta h\|_{H^{t-2s}(\R^n)}
 +\|v\|_{H^a(B_{r_2})}
 +\int_{\R^n}|v(Y)|\omega_s(Y)\,dY\right),
\end{equation}
where $C>0$ depends only on $n,s,a,t,r_1,r_2$ and $\zeta$.
In particular, $C$ is independent of $\ell$.
\end{lemma}

\begin{proof}[\textnormal{\textbf{Proof}}]
 {\it Step 1: The whole-space estimate.}
For $\ell\geq1$ and $|\xi|\geq1$, the symbol satisfies
$m_\ell(\xi)\geq|\xi|^{2s}$. Consequently,
\[
 \langle\xi\rangle^{2t}
 \leq C\langle\xi\rangle^{2(t-2s)}|m_\ell(\xi)|^2
 \qquad\text{for }|\xi|\geq1.
\]
For $w\in L^2(\R^n)$, the product $m_\ell\widehat w$
defines a tempered distribution, since $m_\ell$ is locally
bounded and has at most polynomial growth. If
$A_\ell w\in H^{t-2s}(\R^n)$, then
\[
 \int_{1\leq|\xi|\leq N}\langle\xi\rangle^{2t}
 |\widehat w(\xi)|^2\,d\xi
 \leq C\|A_\ell w\|_{H^{t-2s}(\R^n)}^2.
\]
Letting $N\to\infty$ and using the $L^2$ bound on
$\{|\xi|<1\}$, we conclude that $w\in H^t(\R^n)$ and
\begin{equation}\label{eq:fourier-estimate}
 \|w\|_{H^t(\R^n)}
 \leq C\bigl(\|A_\ell w\|_{H^{t-2s}(\R^n)}+\|w\|_2\bigr),
\end{equation}
with $C$ independent of $\ell$.\smallskip

 {\it Step 2: The commutator estimate.}
For a fixed $\theta\in C_c^\infty(\R^n)$, define
$[A_\ell,\theta]w=A_\ell(\theta w)-\theta A_\ell w$.
We claim that, for every $w\in H^a(\R^n)$,
\begin{equation}\label{eq:commutator}
 \|[A_\ell,\theta]w\|_{H^{t-2s}(\R^n)}
 \leq C\|w\|_{H^a(\R^n)}.
\end{equation}
Here the constant is independent of $\ell$.

We first take $w\in\mathcal S(\R^n)$. By the Fourier
representation of $A_\ell$,
\[
 \widehat{[A_\ell,\theta]w}(\xi)
 =(2\pi)^{-n/2}\int_{\R^n}
 \widehat\theta(\xi-\xi')
 (m_\ell(\xi)-m_\ell(\xi'))\widehat w(\xi')\,d\xi'.
\]
For $|\xi|\geq1$, differentiation of the symbol gives
$|\nabla m_\ell(\xi)|\leq
C|\xi|^{2s-1}(1+\ln|\xi|)$, uniformly in $\ell\geq1$.
If $|\xi'|\geq2$ and $|\xi-\xi'|\leq|\xi'|/2$,
every point of the segment joining $\xi$ and $\xi'$
has norm comparable to $|\xi'|$. The mean value theorem
therefore gives
\begin{align*}
 \langle\xi\rangle^{t-2s}|m_\ell(\xi)-m_\ell(\xi')|
 &\leq C|\xi-\xi'|\langle\xi'\rangle^{t-1}
 (1+\ln\langle\xi'\rangle)\\
 &\leq C|\xi-\xi'|\langle\xi'\rangle^a,
\end{align*}
where the last inequality follows from $t-1<a$.

On the complementary frequency region, we have
$\langle\xi\rangle+\langle\xi'\rangle
\leq C\langle\xi-\xi'\rangle$.
Moreover, $|m_\ell(\xi)|\leq C\langle\xi\rangle^{2s+1}$
for all $\xi\in\R^n$, uniformly in $\ell\geq1$.
Combining these estimates, we obtain, for a sufficiently
large integer $N$,
\[
 \langle\xi\rangle^{t-2s}|m_\ell(\xi)-m_\ell(\xi')|
 \leq C\langle\xi-\xi'\rangle^N\langle\xi'\rangle^a
 \qquad\text{for all }\xi,\xi'\in\R^n.
\]
Consequently,
\[
 \langle\xi\rangle^{t-2s}
 |\widehat{[A_\ell,\theta]w}(\xi)|
 \leq C\int_{\R^n}\langle\xi-\xi'\rangle^N
 |\widehat\theta(\xi-\xi')|
 \langle\xi'\rangle^a|\widehat w(\xi')|\,d\xi'.
\]
Since $\theta\in C_c^\infty(\R^n)$, we have
$\langle\cdot\rangle^N\widehat\theta\in L^1(\R^n)$.
Young's convolution inequality therefore yields
\eqref{eq:commutator} for $w\in\mathcal S(\R^n)$.

The polynomial bound for $m_\ell$ also gives the continuous
mapping $A_\ell:H^a(\R^n)\to H^{a-2s-1}(\R^n)$.
By density of $\mathcal S(\R^n)$ in $H^a(\R^n)$
and continuity of multiplication by smooth cutoffs
on Sobolev spaces, the estimate extends to every
$w\in H^a(\R^n)$, with the same distributional
interpretation of the commutator.\smallskip

{\it Step 3: Localization.}
Choose $\theta\in C_c^\infty(B_{r_2})$ equal to one
on a neighborhood of $\overline B_{r_1}$, with
$\supp\theta$ contained in the interior of $\{\zeta=1\}$.
Choose also $\chi\in C_c^\infty(B_{r_2})$ equal to one
on a neighborhood of $\supp\theta$.

We first note that $\chi v\in H^a(\R^n)$ and
\[
 \|\chi v\|_{H^a(\R^n)}
 \leq C\|v\|_{H^a(B_{r_2})}.
\]
For $a=0$, this follows from the boundedness of $\chi$.
For $0<a<1$, we use
\[
 |\chi(x)v(x)-\chi(y)v(y)|^2
 \leq2\|\chi\|_\infty^2|v(x)-v(y)|^2
 +2|v(y)|^2|\chi(x)-\chi(y)|^2
\]
for $x,y\in B_{r_2}$. The second term is integrable
against $|x-y|^{-n-2a}$ since $\chi$ is Lipschitz
and $a<1$. The interaction with $B_{r_2}^c$ is bounded
by $C\|v\|_{L^2(B_{r_2})}^2$, because $\supp\chi$
is compactly contained in $B_{r_2}$.

Since $\theta\chi=\theta$ and $A_\ell v=h$ in $B_{r_2}$,
we have, in $\mathcal D'(\R^n)$,
\begin{equation}\label{eq:localized}
 A_\ell(\theta v)
 =\theta h+[A_\ell,\theta](\chi v)
 -\theta A_\ell((1-\chi)v).
\end{equation}
The first term satisfies
\[
 \|\theta h\|_{H^{t-2s}(\R^n)}
 \leq C\|\zeta h\|_{H^{t-2s}(\R^n)},
\]
since $\theta h=\theta(\zeta h)$.
Here we use the boundedness of multiplication by
$C_c^\infty$ functions on $H^b(\R^n)$ for every $b\in\R$,
which follows from the Fourier convolution formula,
Young's inequality and
$\langle\xi\rangle^b/\langle\xi'\rangle^b
\leq C_b\langle\xi-\xi'\rangle^{|b|}$.

By~\eqref{eq:commutator} and the preceding cutoff estimate,
the second term satisfies
\[
 \|[A_\ell,\theta](\chi v)\|_{H^{t-2s}(\R^n)}
 \leq C\|v\|_{H^a(B_{r_2})}.
\]

It remains to estimate the last term in~\eqref{eq:localized}.
Since $\chi=1$ on a neighborhood of $\supp\theta$,
for $x$ in a sufficiently small fixed neighborhood
of $\supp\theta$ we have
\[
 A_\ell((1-\chi)v)(x)
 =-\int_{\R^n}(1-\chi(y))v(y)J_\ell(x-y)\,dy.
\]
This representation holds distributionally by testing
against smooth functions supported in that neighborhood
and using the symmetry of $J_\ell$ and Fubini's theorem.
The separated supports and the kernel estimates give
\[
 |J_\ell(x-y)|+|\nabla J_\ell(x-y)|
 \leq C\omega_s(y)
\]
whenever $x$ belongs to this neighborhood and
$1-\chi(y)\ne0$. Differentiation under the integral
therefore yields
\[
 \|\theta A_\ell((1-\chi)v)\|_{H^1(\R^n)}
 \leq C\int_{\R^n}|v(y)|\omega_s(y)\,dy.
\]
Since $t-2s<1$, the same bound holds for the
$H^{t-2s}(\R^n)$ norm.

Combining the estimates for the three terms in
\eqref{eq:localized} gives
\[
 \|A_\ell(\theta v)\|_{H^{t-2s}(\R^n)}
 \leq C\left(
 \|\zeta h\|_{H^{t-2s}(\R^n)}
 +\|v\|_{H^a(B_{r_2})}
 +\int_{\R^n}|v(y)|\omega_s(y)\,dy\right).
\]
Applying~\eqref{eq:fourier-estimate} to $\theta v$,
using $\|\theta v\|_2\leq C\|v\|_{H^a(B_{r_2})}$
and recalling that $\theta=1$ on $B_{r_1}$,
we obtain~\eqref{eq:sobolev-local}.
All constants are independent of $\ell$.
\end{proof}

\begin{proof}[\textnormal{\textbf{Proof of Theorem~\ref{thm:vector}}}]
Let $u_\eps$, $U_\eps$ and $I_\eps(X)$ be as in
Subsection~\ref{subsec:regularized}.
We first prove that $u_\eps\to u$ in
$\cH^{s+\ln}(\R^n)$. For $h\in\R^n$, set
$w_h=u(\cdot+h)-u$. Since $w_h\in L^2(\R^n)$,
the approximate identity property gives
$w_h*\eta_\eps\to w_h$ in $L^2(\R^n)$.
Moreover, by Young's inequality,
$\|w_h*\eta_\eps-w_h\|_2\leq2\|w_h\|_2$.
Since
$\int_{\R^n}\|w_h\|_2^2k_s(|h|)\,dh<\infty$
by the weighted energy estimate in Section~\ref{sec:prelim},
dominated convergence yields
\[
 \int_{\R^n}\|w_h*\eta_\eps-w_h\|_2^2k_s(|h|)\,dh
 \longrightarrow0.
\]
Together with $u_\eps\to u$ in $L^2(\R^n)$, this proves
the asserted strong convergence in $\cH^{s+\ln}(\R^n)$.

Since $u_\eps\in C_c^\infty(\R^n)$, Lemma~\ref{lem:smooth-identity}
gives
\[
 I_\eps(X)=-\frac14\iint_{\R^{2n}}
 |u_\eps(x)-u_\eps(y)|^2D_X(x,y)\,dx\,dy.
\]
By the bound $|D_X(x,y)|\leq C\|DX\|_\infty k_s(|x-y|)$,
the Cauchy--Schwarz inequality and the preceding weighted
energy convergence, we obtain
\[
 \lim_{\eps \to0^+}I_\eps(X)
 =-\frac14\iint_{\R^{2n}}|u(x)-u(y)|^2D_X(x,y)\,dx\,dy.
\]
The double integral is absolutely convergent by the same
kernel bound. Combining this limit with
Lemma~\ref{lem:transfer} and Proposition~\ref{prop:boundary}
gives~\eqref{eq:vector}. In particular, the limit is
independent of the choice of $\eta$.

If $u\in W^{1,1}(\R^n)$, then
$\nabla U_\eps=(\nabla u)*\kappa_\eps\to\nabla u$
in $L^1(\R^n)$. Since $fX\in L^\infty(\Omega;\R^n)$,
it follows that
\[
 \lim_{\eps \to0^+}\int_\Omega fX\cdot\nabla U_\eps\,dx
 =\int_\Omega fX\cdot\nabla u\,dx.
\]
This completes the proof.
\end{proof}

\begin{proof}[\textnormal{\textbf{Proof of Corollary~\ref{cor:pohozaev}}}]
{\it Part $(i)$: } Take $X(x)=x$ and write $r=|x-y|$. By the definition
of $D_X$ in~\eqref{eq:DX} and the expression for
$K_{s+\ln}$, we have
\[
 D_X(x,y)=2nK_{s+\ln}(r)+rK_{s+\ln}'(r)
 =(n-2s)K_{s+\ln}(r)-2c_{n,s}r^{-n-2s}.
\]
Consequently,
\[
 -\frac14\iint_{\R^{2n}}|u(x)-u(y)|^2D_X(x,y)\,dx\,dy
 =\frac{2s-n}{2}\cE_{s+\ln}(u,u)+\cE_s(u,u).
\]
Taking $u$ as a test function in the variational equation
gives $\cE_{s+\ln}(u,u)=\int_\Omega uf\,dx$.
Substituting these identities into~\eqref{eq:vector}
proves~\eqref{eq:pohozaev-reg}. The assertion concerning
the usual gradient integral follows from the final statement of Theorem~\ref{thm:vector}.
\medskip

{\it Part $(ii)$: } For the constant vector field $X=e_i$, we have $D_X=0$.
Thus~\eqref{eq:vector} gives
\[
 \lim_{\eps \to0^+}\int_\Omega
 f_1\,\partial_i(u*\kappa_\eps)\,dx
 =-\Gamma(1+s)^2\int_{\partial\Omega}c_u^2\nu_i\,d\sigma.
\]
Since $u+v$ is a variational solution with right-hand side
 $f_1+f_2$, and $c_{u+v}=c_u+c_v$ by~\eqref{eq:trace},
applying the preceding identity to $u+v$ and subtracting
the corresponding identities for $u$ and $v$ yields
\eqref{eq:ibp}.

If $u,v\in W^{1,1}(\R^n)$, then
$\partial_i(u*\kappa_\eps)\to\partial_i u$ and
$\partial_i(v*\kappa_\eps)\to\partial_i v$ in $L^1(\R^n)$.
Since  $f_1,f_2\in L^\infty(\Omega)$, the regularized integral
converges to the usual one.
\end{proof}

\section{Applications to semilinear equations}
\label{sec:applications}

In this section, we derive the Pohozaev and integration by
parts identities by applying Theorem~\ref{thm:vector} to
dilations and translations, respectively. We then establish
the identities for semilinear equations and Dirichlet
eigenfunctions. Finally, a comparison of the two quadratic
forms under dilation gives nonexistence for supercritical
equations on sufficiently small domains. No sign condition
on the solution is required.

We first apply Lemma~\ref{lem:sobolev} on successively smaller
balls to obtain local $H^1$ estimates. The boundary decay
controls the rescaled solutions and their weighted tails,
allowing us to sum the gradient estimates over boundary layers.

\begin{proposition}
\label{prop:gradient}
Let $g$ be of class $C^1$ on a
neighborhood of $\overline\Omega\times\R$  {and let} $u\in\cH_0^{s+\ln}(\Omega)\cap L^\infty(\Omega)$
be a weak solution of \eqref{eq:semilinear-problem}. Then
$u\in W^{1,1}(\R^n)$
if one of the following conditions holds:
 \begin{enumerate}
  \item[\textup{(a)}] $s\geq 1/2$;

  \item[\textup{(b)}] $g(x,u(x))\in W^{1,\infty}(\Omega)$;

  \item[\textup{(c)}]
  $M:=\|u\|_{L^\infty(\Omega)}<+\infty$ and the function  $g$ is
  Lipschitz on $B\times[-M,M]$ for every ball
  $B\subset\Omega$, with a common Lipschitz constant.\\
  In particular, this condition holds if $g$ is
  Lipschitz on a neighborhood of
  $\overline\Omega\times[-M,M]$, or if
  $g(x,t)=g(t)$ is  locally Lipschitz  continuous.
 \end{enumerate}

\end{proposition}

\begin{proof}[\textnormal{\textbf{Proof}}]
{\it Step 1: Uniform estimates on rescaled interior balls.}
For $x\in\Omega$ with $d_x=\delta(x)$ sufficiently small,
set $r=d_x/8$ and $\ell=\ln(1/r)$. Define
\[
 v(Y)=\frac{u(x+rY)}{\rho_{s,R}(d_x)},
 \qquad Y\in\R^n,
\]
and, for $Y\in B_4$, set
\[
  h(Y)=\frac{r^{2s}}{2\ell\rho_{s,R}(d_x)}g(x+rY,u(x+rY)).
\]
Since $B_{4r}(x)\subset\Omega$, the rescaling identity
\eqref{eq:rescaling} gives $A_\ell v=h$ in $B_4$
in the distributional sense. Moreover,
$d_x/2\leq\delta(x+rY)\leq3d_x/2$ for $Y\in B_4$.
By~\eqref{eq:trace-decay} and the dilation estimates
for $\rho_{s,R}$, we have $\|v\|_{L^\infty(B_4)}\leq C$.
The definition of $h$ also gives
\[
 \|h\|_{L^\infty(B_4)}
  \leq C\frac{d_x^s}{\sqrt{\ln(1/d_x)}}  \|g(\cdot,u)\|_{L^\infty(\Omega)}
 \leq C.
\]

We next estimate the weighted tail of $v$.
Since $\delta_0$ is $1$-Lipschitz,
$\delta_0(x+rY)\leq d_x+r|Y|\leq d_x(1+|Y|)$.
Fix $\theta\in(0,s)$ and let $r_1>0$ be as in
Lemma~\ref{lem:rescaled-trace}. For sufficiently small
$d_x$, the monotonicity of $\rho_{s,R}$,
\eqref{eq:trace-decay} and~\eqref{eq:ratio} give
\[
 |v(Y)|\leq C(1+|Y|)^{s+\theta}
 \qquad\text{for a.e. }Y\in B_{r_1/(2d_x)}.
\]
Since $\theta<s$, we obtain
\[
 \int_{B_{r_1/(2d_x)}}|v(Y)|\omega_s(Y)\,dY
 \leq C\int_0^\infty
 \frac{r^{n-1}(1+\ln(1+r))}{(1+r)^{n+s-\theta}}\,dr
 \leq C.
\]
On the complementary region, we use the global bound
$|v|\leq\|u\|_\infty/\rho_{s,R}(d_x)$ to obtain
\[
 \int_{|Y|>r_1/(2d_x)}|v(Y)|\omega_s(Y)\,dY
 \leq\frac{Cd_x^{2s}(1+\ln(1/d_x))}{\rho_{s,R}(d_x)}
  \leq Cd_x^s {(}\ln(1/d_x) )^{3/2}.
\]
Consequently,
\begin{equation}\label{eq:depth-bounds}
 \|v\|_{L^2(B_4)}+\int_{\R^n}|v|\omega_s\,dY
 +\|h\|_{L^\infty(B_4)}\leq C,
\end{equation}
where $C$ is independent of $x$ and $d_x$.\smallskip

 {\it Step 2: Regularity of the rescaled right-hand side.}
 We distinguish the three conditions in Proposition~\ref{prop:gradient}.

Under condition~\textup{(a)}, we have $s\geq1/2$,
so $t-2s\leq0$ for every $0<t\leq1$.
Thus the bound for $h$ in~\eqref{eq:depth-bounds}
is sufficient to control the localized right-hand side
in $H^{t-2s}(\R^n)$.

Under condition~\textup{(b)}, the restriction of
 $g(\cdot,u)\in W^{1,\infty}(\Omega)$ to $B_{4r}(x)$ has a Lipschitz
representative with Lipschitz constant at most
$\|\nabla g(\cdot,u)\|_{L^\infty(\Omega)}$. This follows by
mollification on smaller concentric balls and passage
to the limit. Hence, for $Y,Z\in B_4$,
\[
 |h(Y)-h(Z)|
  \leq\frac{r^{2s+1}  \|\nabla g(\cdot,u)\|_{L^\infty(\Omega)}}
 {2\ell\rho_{s,R}(d_x)}|Y-Z|
 \leq C|Y-Z|.
\]
Together with~\eqref{eq:depth-bounds}, this gives
$\|h\|_{H^a(B_4)}\leq C_a$ for every $0\leq a<1$.

Under condition~\textup{(c)}, we have
\[
 h(Y)=\frac{r^{2s}}{2\ell\rho_{s,R}(d_x)}
   g(x+rY,\rho_{s,R}(d_x)v(Y)).
\]
Since the values of $u$ belong to $[-M,M]$, where
$M=\|u\|_\infty$, the Lipschitz assumption on  $g$ gives,
for a.e. $Y,Z\in B_4$,
\begin{align*}
 |h(Y)-h(Z)|
 &\leq C\left(
 \frac{r^{2s+1}}{2\ell\rho_{s,R}(d_x)}|Y-Z|
 +\frac{r^{2s}}{2\ell}|v(Y)-v(Z)|
 \right)\\
 &\leq C\bigl(|Y-Z|+|v(Y)-v(Z)|\bigr).
\end{align*}
Both coefficients are uniformly bounded as $d_x \to0^+$.
For every ball $B\subset B_4$ and $0<a<1$, integration
against $|Y-Z|^{-n-2a}$ therefore gives
\[
 \|h\|_{H^a(B)}
 \leq C_a\bigl(1+\|v\|_{H^a(B)}\bigr),
\]
where we used~\eqref{eq:depth-bounds} and
$\int_0^8r^{1-2a}\,dr<\infty$.
The same estimate holds for $a=0$ by the $L^\infty$
bound for $h$.

In particular, under conditions~\textup{(b)} and~\textup{(c)},
for every $\zeta\in C_c^\infty(B)$ and $0\leq a<1$,
the cutoff estimate established in the proof of
Lemma~\ref{lem:sobolev} gives
\[
 \|\zeta h\|_{H^a(\R^n)}
 \leq C\bigl(1+\|v\|_{H^a(B)}\bigr)
\]
whenever $v\in H^a(B)$.\smallskip

 {\it Step 3: Sobolev iteration.}
Set $a_0=0$ and $a_{j+1}=\min\{a_j+s,1\}$.
Let $N$ be the first integer such that $a_N=1$,
and choose radii $4=R_0>R_1>\cdots>R_N=1$,
depending only on $s$. We prove by induction that
$\|v\|_{H^{a_j}(B_{R_j})}\leq C_j$ for $0\leq j\leq N$.
The case $j=0$ follows from~\eqref{eq:depth-bounds}.

Suppose that the estimate holds for some $j<N$.
We apply Lemma~\ref{lem:sobolev} with
$a=a_j$, $t=a_{j+1}$, $r_1=R_{j+1}$ and $r_2=R_j$.
Since $0<s<1$, we have $a_{j+1}<a_j+1$ and
$a_{j+1}-2s\leq a_j$.
Choose $\zeta_j\in C_c^\infty(B_{R_j})$ equal to one
on a neighborhood of $\overline B_{R_{j+1}}$.
Under condition~\textup{(a)}, the inequality
$a_{j+1}-2s\leq0$ and~\eqref{eq:depth-bounds} give
$\|\zeta_jh\|_{H^{a_{j+1}-2s}(\R^n)}\leq C$.
Under conditions~\textup{(b)} and~\textup{(c)},
Step~2 and the induction hypothesis give
\[
 \|\zeta_jh\|_{H^{a_{j+1}-2s}(\R^n)}
 \leq C\|\zeta_jh\|_{H^{a_j}(\R^n)}
 \leq C\bigl(1+\|v\|_{H^{a_j}(B_{R_j})}\bigr)\leq C.
\]
The remaining terms on the right-hand side of
\eqref{eq:sobolev-local} are controlled by the induction
hypothesis and~\eqref{eq:depth-bounds}. Thus
$\|v\|_{H^{a_{j+1}}(B_{R_{j+1}})}\leq C_{j+1}$.
After $N$ steps, we obtain
\[
 \|v\|_{H^1(B_1)}\leq C,
\]
uniformly in $x$ and $d_x$.

In particular, at $s=1/2$, the iteration consists of
the two steps $0\to1/2\to1$, with right-hand sides
in $H^{-1/2}$ and $L^2$, respectively.
Thus bounded data suffice also at this endpoint.

On every compact subset of $\Omega$, the same iteration
applies with a fixed radius $r<e^{-1}$ such that all
balls $B_{4r}(x)$ under consideration are contained
in $\Omega$, and with $v(Y)=u(x+rY)$.
In this case the global boundedness of $u$ gives the
local $L^2$ and weighted-tail estimates directly,
while the rescaled right-hand side satisfies the same
regularity estimates as in Step~2.
Consequently, $u\in H^1_{\mathrm{loc}}(\Omega)$.\smallskip

 {\it Step 4: Global gradient integrability and zero extension.}
Returning to the original variables and applying
Cauchy--Schwarz on $B_1$, we obtain
\begin{equation}\label{eq:gradient-ball}
 \int_{B_{d_x/8}(x)}|\nabla u(y)|\,dy
 =r^{n-1}\rho_{s,R}(d_x)\int_{B_1}|\nabla v(Y)|\,dY
 \leq Cd_x^{n-1}\rho_{s,R}(d_x).
\end{equation}

For sufficiently large integers $j$, define the boundary layers
$D_j=\{x\in\Omega:2^{-j-1}<\delta(x)\leq2^{-j}\}$.
By the boundary-layer volume estimate in
Section~\ref{sec:prelim},
$|\{x\in\Omega:\delta(x)<2^{1-j}\}|\leq C2^{-j}$.
Choose a maximal $2^{-j}/32$-separated set of points
$x_{j,1},\ldots,x_{j,N_j}$ in $D_j$.
The balls $B_{2^{-j}/64}(x_{j,k})$ are pairwise
disjoint and contained in the enlarged boundary layer.
Comparing their volumes gives
$N_j\leq C2^{j(n-1)}$.
By maximality and $\delta(x_{j,k})>2^{-j-1}$,
\[
 D_j\subset\bigcup_{k=1}^{N_j}B_{2^{-j}/32}(x_{j,k})
 \subset\bigcup_{k=1}^{N_j}
 B_{\delta(x_{j,k})/8}(x_{j,k}).
\]
Using~\eqref{eq:gradient-ball} and the monotonicity
of $\rho_{s,R}$, we obtain
\begin{align*}
 \int_{D_j}|\nabla u|\,dx
 &\leq C\sum_{k=1}^{N_j}
 \delta(x_{j,k})^{n-1}\rho_{s,R}(\delta(x_{j,k}))\\
 &\leq CN_j2^{-j(n-1)}\rho_{s,R}(2^{-j})
 \leq C\rho_{s,R}(2^{-j}).
\end{align*}
Since $s>0$, the series
$\sum_j\rho_{s,R}(2^{-j})$ converges.
Together with the local $H^1$ regularity on compact subsets
of $\Omega$, this proves $\nabla u\in L^1(\Omega)$
and hence $u\in W^{1,1}(\Omega)$.

It remains to verify that the zero extension belongs to
$W^{1,1}(\R^n)$. Choose a Lipschitz function
$\chi:[0,\infty)\to[0,1]$ such that $\chi=0$ on $[0,1]$
and $\chi=1$ on $[2,\infty)$, and set
$\chi_\eps(x)=\chi(\delta(x)/\eps)$ in $\Omega$.
Then $|\nabla\chi_\eps|\leq C/\eps$ a.e. in $\Omega$,
and $\chi_\eps u$ has compact support in $\Omega$.
Its zero extension therefore belongs to $W^{1,1}(\R^n)$.

By~\eqref{eq:trace-decay} and the boundary-layer volume
estimate,
\[
 \int_\Omega|u||\nabla\chi_\eps|\,dx
 \leq C\eps^{-1}\rho_{s,R}(2\eps)
 |\Omega\cap\{\delta<2\eps\}|
 \leq C\rho_{s,R}(2\eps)\longrightarrow0.
\]
Since $u,\nabla u\in L^1(\Omega)$ and
$\chi_\eps\to1$ pointwise in $\Omega$, dominated convergence
also gives
\[
 \|(1-\chi_\eps)u\|_{L^1(\Omega)}
 +\|(1-\chi_\eps)\nabla u\|_{L^1(\Omega)}
 \longrightarrow0.
\]
By the product rule, the zero extensions of $\chi_\eps u$
converge in $W^{1,1}(\R^n)$ to the zero extension of $u$,
which proves the proposition.
\end{proof}

\begin{proof}[\textnormal{\textbf{Proof of Theorem~\ref{cor:semilinear}}}] 
Since $u$ is bounded and $g$ is locally Lipschitz,
$g(u)\in L^\infty(\Omega)$. By condition~\textup{(c)}
in Proposition~\ref{prop:gradient},
the zero extension of $u$ belongs to $W^{1,1}(\R^n)$.

Let $M=\|u\|_\infty$. After modifying $g$ outside
$[-M,M]$, we may assume that $g\in C^1(\R)$ has bounded
derivative and satisfies $g(0)=0$. Recall that $G(t)=\int_0^tg(a)\,da$.  The Sobolev chain
rule~\cite[Proposition~9.5]{Brezis2011}, applied with
$p=1$, gives $G(u)\in W^{1,1}(\R^n)$ and 
$\nabla G(u)=g(u)\nabla u$ a.e. in $\R^n$.
Moreover, $G(u)=0$ a.e. in $\Omega^c$.
Since $xG(u)$ is a compactly supported
$W^{1,1}(\R^n;\R^n)$ vector field, integration of its
divergence gives
\[
 \int_\Omega g(u)x\cdot\nabla u\,dx
 =\int_{\R^n}x\cdot\nabla G(u)\,dx
 =-n\int_\Omega G(u)\,dx.
\]
Inserting this identity into~\eqref{eq:pohozaev-reg}
proves~\eqref{eq:semilinear}.

Since $G$ is of class $C^1$
on a neighborhood of $\overline\Omega\times\R$,
its first derivatives are bounded on
$\overline\Omega\times[-M,M]$. In particular,
$g$ satisfies the Lipschitz condition in
 Proposition~\ref{prop:gradient}\textup{(c)} on each interior
ball, with a common Lipschitz constant.
Hence $u\in W^{1,1}(\R^n)$.

By the Sobolev chain rule, for a.e. $x\in\Omega$,
\[
 \nabla(G(x,u(x)))
 =\nabla_xG(x,u(x))+g(x,u(x))\nabla u(x).
\]
This identity can also be obtained by mollifying $u$
locally in $\Omega$ and passing to the limit in $L^1_{\rm loc}$,
using the boundedness of the first derivatives of $G$
on $\overline\Omega\times[-M,M]$.
Since $\Omega$ is bounded and $u\in W^{1,1}(\Omega)$,
we have $G(\cdot,u)\in W^{1,1}(\Omega)$.
Moreover,  $G(x,0)=0$ and, since $g=\partial_tG$ is bounded on $\overline\Omega\times[-M,M]$, we have $|G(x,u(x))|\leq C|u(x)|$.
Thus the cutoff argument at the end of the proof of
Proposition~\ref{prop:gradient}, together with
\eqref{eq:trace-decay}, shows that the zero extension
of $G(\cdot,u)$ belongs to $W^{1,1}(\R^n)$.

Integrating the divergence of the zero extension of
$xG(x,u(x))$ gives
\[
 \int_\Omega g(x,u)x\cdot\nabla u\,dx
 =-n\int_\Omega G(x,u)\,dx
 -\int_\Omega x\cdot\nabla_xG(x,u)\,dx.
\]
Substitution into~\eqref{eq:pohozaev-reg} yields the
non-autonomous identity.\medskip
 
{\it Finally, we show part $(b)$.} We first verify that $u$ is bounded. Writing the eigenvalue
equation as $(-\Delta)^{s+\ln}u+Vu=0$ with $V=-\lambda$,
we have $V\in L^\infty(\Omega)$ and the zero right-hand
side belongs to $L^q(\Omega)$ for every
$q>\max\{1,n/(2s)\}$. By~\cite[Theorem~1.4(ii)]{CCH},
we obtain $u\in L^\infty(\Omega)$.
The boundedness estimate in that theorem requires no sign
condition on $V$, and its proof applies to bounded open sets
that are not necessarily connected.

Note that  $g(t)=\lambda t$ and $G(t)=\lambda t^2/2$.
This gives
\[
 \Gamma(1+s)^2\int_{\partial\Omega}
 c_u^2(x\cdot\nu)\,d\sigma
 =s\lambda\|u\|_2^2+\cE_s(u,u),
\]
which proves~\eqref{eq:eigen}.

Moreover, Proposition~\ref{prop:gradient}\textup{(c)}
gives $u\in W^{1,1}(\R^n)$. Since $u$ is bounded and
vanishes outside $\Omega$, we have $u^2\in W^{1,1}(\R^n)$
with compact support. Hence, for every $i=1,\ldots,n$,
\[
 \int_\Omega\lambda u\partial_i u\,dx
 =\frac{\lambda}{2}\int_{\R^n}\partial_i(u^2)\,dx=0.
\]
Taking $v=u$ in Corollary~\ref{cor:pohozaev} $(ii)$, we conclude that
$\int_{\partial\Omega}c_u^2\nu_i\,d\sigma=0$.
\end{proof}

The additional term $\cE_s(u,u)$ in~\eqref{eq:semilinear}
prevents a direct application of the classical Pohozaev
nonexistence argument. To treat supercritical equations,
we show that on sufficiently small dilates of a fixed domain,
the fractional-logarithmic energy controls the fractional
energy with a coefficient tending to infinity as the
dilation radius tends to zero.

\begin{proof}[\textnormal{\it {Proof of Theorem~\ref{cor:nonexistence}}}]
 {\it Step 1: Energy comparison under dilation.}
We first recall that $\lambda_{1,s}^{\rm frac}(D)>0$.
Indeed, choose $L>0$ such that $D\subset B_L$.
For every $w\in H^s(\R^n)$ vanishing a.e. in $D^c$,
the definition of $\cE_s$ gives
\[
 \cE_s(w,w)\geq c_{n,s}\int_D|w(x)|^2
 \int_{\{2L<|y|<3L\}}\frac{dy}{|x-y|^{n+2s}}\,dx
 \geq cL^{-2s}\|w\|_2^2.
\]
Consequently, $\lambda_{1,s}^{\rm frac}(D)\geq cL^{-2s}>0$.

Since $\min_{a>0}a\ln a=-e^{-1}$, we have
\[
 |\xi|^{2s}\ln|\xi|^2
 =\frac1s|\xi|^{2s}\ln|\xi|^{2s}
 \geq-\frac1{es}.
\]
By the Fourier representations of the quadratic forms
and the definition of $\lambda_{1,s}^{\rm frac}(D)$,
for every $w\in\cH_0^{s+\ln}(D)$,
\[
 \cE_{s+\ln}(w,w)\geq-\frac1{es}\|w\|_2^2
 \geq-\frac{1}{es\lambda_{1,s}^{\rm frac}(D)}
 \cE_s(w,w).
\]

Now let $u\in\cH_0^{s+\ln}(rD)$ and set $w(Y)=u(rY)$.
Changing variables in the energy norm gives
$w\in\cH_0^{s+\ln}(D)$. The Fourier representations yield
$\cE_s(u,u)=r^{n-2s}\cE_s(w,w)$ and
\[
 \cE_{s+\ln}(u,u)
 =r^{n-2s}\bigl(\cE_{s+\ln}(w,w)
 +2\ln(1/r)\cE_s(w,w)\bigr).
\]
Combining these identities with the preceding energy bound,
we obtain
\begin{equation}\label{eq:small-domain}
 \cE_{s+\ln}(u,u)\geq
 \left(2\ln(1/r)-\frac1{es\lambda_{1,s}^{\rm frac}(D)}\right)
 \cE_s(u,u).
\end{equation}
\smallskip

{\it Step 2: Application of the Pohozaev identity.}
Suppose that $u\not\equiv0$ is a bounded variational solution
of the pure-power equation in $\Omega=rD$. 
Since $p>2n/(n-2s)>2$, the function
$F(t)=|t|^{p-2}t$ is locally Lipschitz and
$G(t)=|t|^p/p$. Testing the variational equation with $u$
gives $\cE_{s+\ln}(u,u)=\int_\Omega|u|^p\,dx$.
Corollary~\ref{cor:semilinear} therefore yields
\[
 a_p\cE_{s+\ln}(u,u)
 +\Gamma(1+s)^2\int_{\partial\Omega}
 c_u^2(x\cdot\nu)\,d\sigma
 =\cE_s(u,u),
\]
where $a_p=(n-2s)/2-n/p>0$.

For $x=rz$ with $z\in\partial D$, the exterior unit
normals satisfy $\nu_\Omega(x)=\nu_D(z)$.
Thus $x\cdot\nu_\Omega(x)=rz\cdot\nu_D(z)\geq0$
by the assumption on $D$, and the preceding identity gives
\[
 a_p\cE_{s+\ln}(u,u)\leq\cE_s(u,u).
\]
On the other hand, the restriction on $r$ in
 Theorem~\ref{cor:nonexistence} is equivalent to
\[
 a_p\left(2\ln(1/r)
 -\frac1{es\lambda_{1,s}^{\rm frac}(D)}\right)>1.
\]
Since $u\not\equiv0$, we have $\cE_s(u,u)>0$.
It follows from~\eqref{eq:small-domain} that
$a_p\cE_{s+\ln}(u,u)>\cE_s(u,u)$, a contradiction.
Hence $u=0$.
\end{proof}

\section*{Declaration on AI-assisted tools}

AI-assisted tools were used for exploratory calculations
and drafting. The author takes responsibility for the
mathematical content and references.

\end{document}